\documentclass[a4paper,british]{article}

\usepackage[utf8]{inputenc}

\usepackage[T1]{fontenc}
\usepackage{lmodern}
\usepackage{fixcmex} 
\usepackage{inconsolata} 

\usepackage{tabularray}
\UseTblrLibrary{booktabs, siunitx}
\usepackage[british]{babel}

\usepackage{amsthm}
\usepackage{thmtools} 
\usepackage{amssymb}
\usepackage{siunitx} 
\usepackage[super]{nth}

\usepackage{tikz}
\graphicspath{{img/}}

\usepackage{geometry}
\newgeometry{vmargin={15mm,20mm},hmargin={45mm,45mm}}

\usepackage[font=small,skip=1ex]{caption}

\usepackage{float}
\usepackage{placeins} 

\usepackage{enumitem}
\setlist{itemsep=0pt}

\usepackage[backend=biber,isbn=false,style=alphabetic]{biblatex}
\AtEveryBibitem{\clearlist{language}}
\usepackage{csquotes}
\usepackage{hyperref}
\usepackage{cleveref}

\newtheorem{theorem}{Theorem}
\newtheorem{complement}[theorem]{Complement}
\newtheorem{claim}[theorem]{Claim}
\crefname{claim}{claim}{claims}
\Crefname{claim}{Claim}{Claims}
\newtheorem{proposition}[theorem]{Proposition}

\theoremstyle{remark}
\newtheorem{remark}[theorem]{Remark}

\theoremstyle{definition}
\newtheorem{definition}[theorem]{Definition}

\usepackage{crossreftools}
\renewcommand{\cal}{\mathcal}

\title{On regular hexagonal monotiles with edge rules or vertex rules}
\author{Arnaud Chéritat, Ortwin Schenker}

\begin{document}


\maketitle

\renewcommand{\thefootnote}{\fnsymbol{footnote}}
\footnotetext{Mathematics subject classification (MSC2020): 52C20, 05B45.}
\renewcommand{\thefootnote}{\arabic{footnote}}

\begin{abstract}
We classify all possible matching rules for a single hexagon with labelled edges, according to whether or not they can tile the plane. We do this in the case reflection is allowed, and again in the case reflection is disallowed.
In every case where tilings exist, a periodic tiling also exists, so there is no chiral aperiodic monotile in this setting.

On the other hand, we exhibit a vertex rule on a single hexagon with marked corners, for which there are tilings, but only non-periodic ones: actually its tilings are closely related to Spectre tilings. Moreover, no whole-plane tiling can include a reflected tile, even if reflection is allowed.

The set of all possible labelled edge rules (or vertex rules) bears a partial ordering, which makes their classification simpler.
\end{abstract}


\tableofcontents


\section{An aperiodic vertex rule}\label{sec:vertex}

\begin{figure}[htbp]
\begin{center}
\includegraphics[width=10cm]{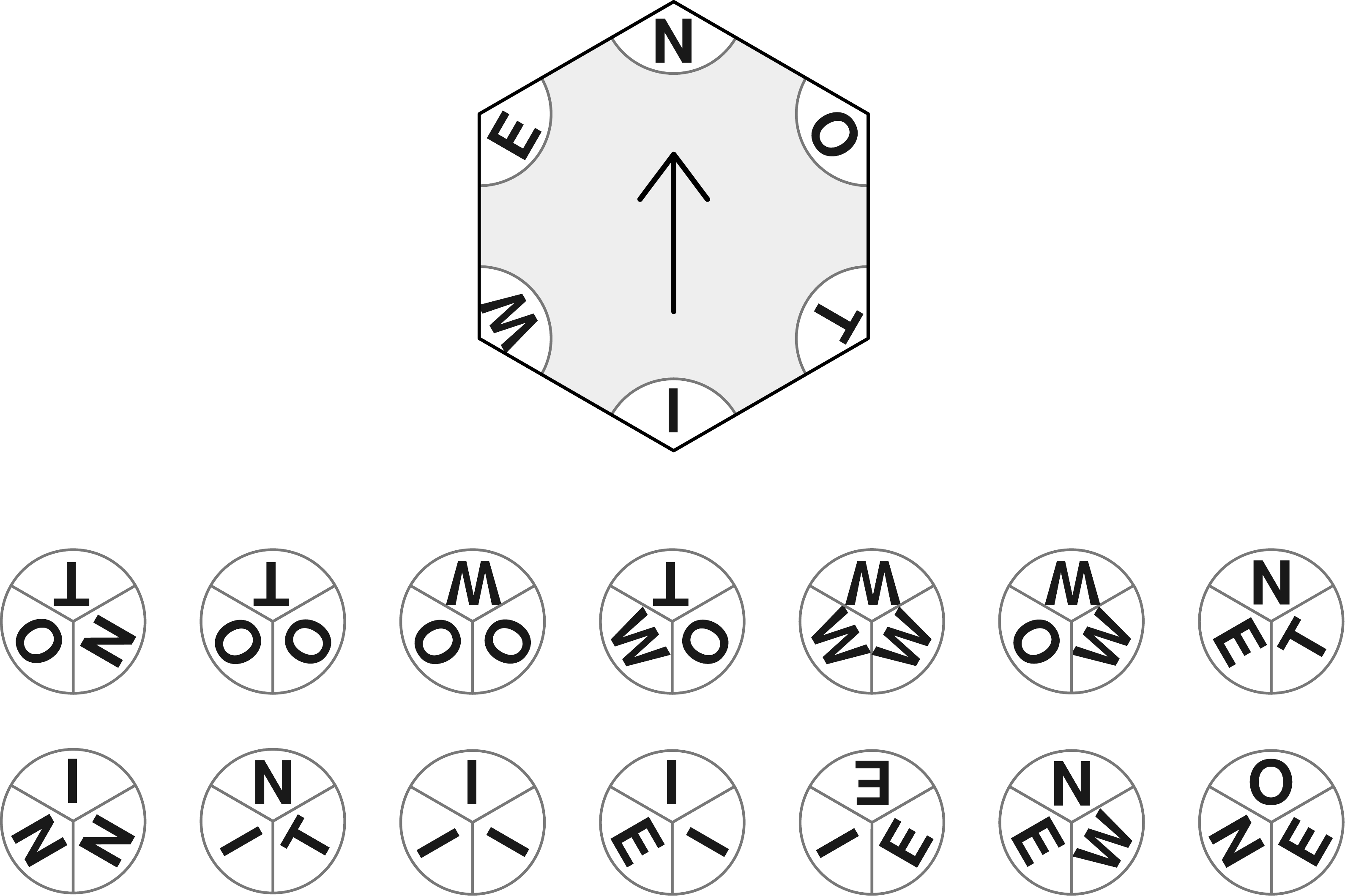}
\end{center}
\caption{The 6 vertices of the hexagon are labelled in \emph{clockwise} order: W, E, N, O, T, I.
The 14 allowed triads are shown below. Read in \emph{anticlockwise} order, they are TON, TOO, WOO, TWO, WWW, WOW, NET, INN, NIT, III, IEI, EIE, NEW, ONE. The arrow, which points to N, is not part of the rule: it is used as an orientation reference for other pictures in this article.}
\label{fig:hvr}
\end{figure}

\Cref{fig:hvr} shows a marking of the vertices of a regular hexagon, together with a matching rule, which we nicknamed WE-NOT-I.

\begin{theorem}\label{thm:wenoti}
  The regular hexagon endowed with the WE-NOT-I vertex marking and matching rule can tile the plane without reflection, but none of its tilings without reflection has a period. These tilings follow the unique hierarchy of Spectre tilings.
\end{theorem}

To our knowledge, there was no aperiodic vertex rule monotile known before.\footnote{In this article, a set of marked vertex matching rules for a single tile is called here a \emph{vertex rule monotile} when it can tile the plane. We call it \emph{aperiodic} when all its tilings are non-periodic.}

\medskip

The proof goes by setting up an equivalence (mutual local derivability) between the WE-NOT-I rule and a 9 hexagons tileset with edge rules, which we call here Spectre-hex and that \cite{Spectre} showed are combinatorially equivalent to Spectre tilings.
In \Cref{sub:sh-to-w} we show how to derive WE-NOT-I tilings from Spectre-hex tilings.
In \Cref{sub:w-to-sh} we show how to perform the inverse derivation. The statement about unique hierarchy will be made more precise and justified in \Cref{sub:uh}.

\begin{complement}\label{wenoti-compl}
  If we add the reflection of the WE-NOT-I tile and keep the same set of allowed triads (i.e.\ we do not add their reflections to the pool), then there is no whole-plane tiling that contains one or more reflected tiles.
\end{complement}

We justify it at the beginning of \Cref{sub:w-to-sh}.

\FloatBarrier

\subsection{The Spectre-hex tileset and the derived vertex rule}\label{sub:sh-to-w}

\begin{figure}[htbp]
\begin{center}
\includegraphics[scale=.4]{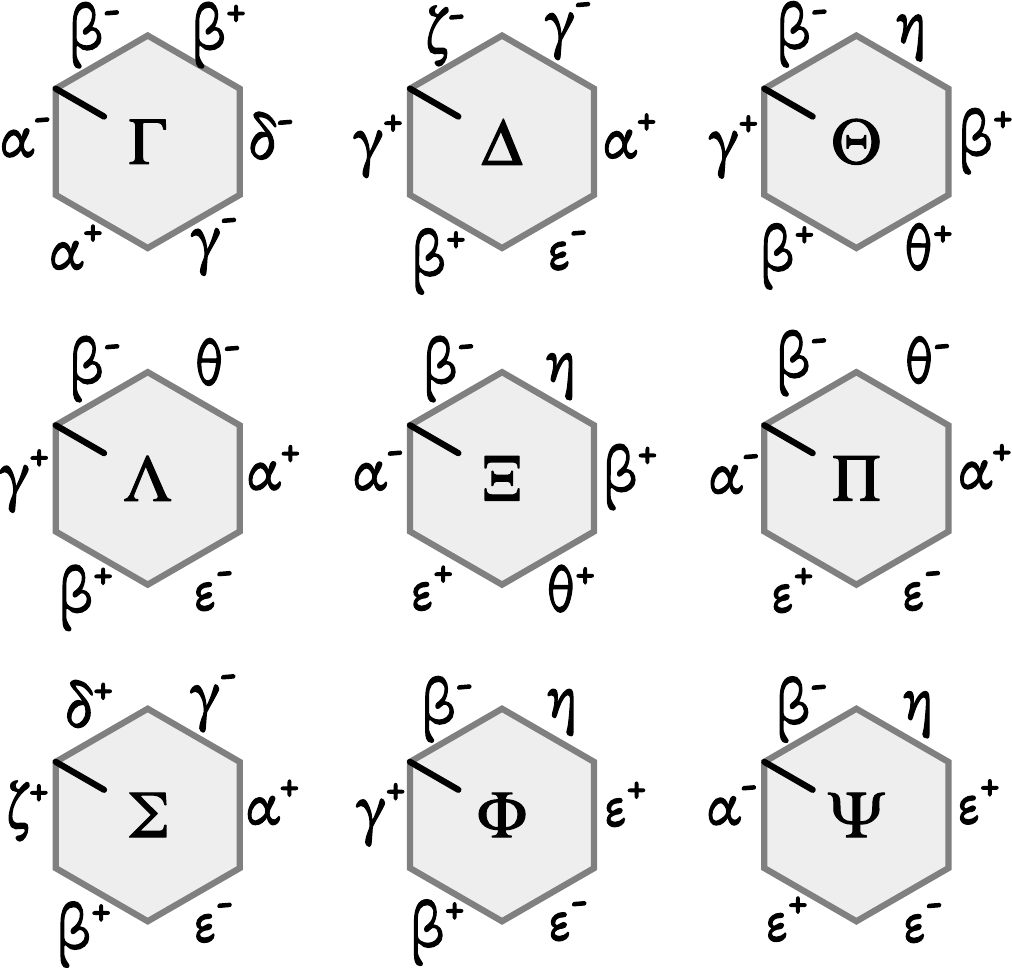}
\end{center}
\caption{Spectre-hex tileset. The rule is that an edge with a letter goes with an edge with the same letter, and if a letter bears a sign then the matched one must bear the opposite sign. This figure is an adaptation of Figure 4.2 in \cite{Spectre}.}
\label{fig:Spectre-hexs}
\end{figure}

In \cite{Spectre}, it was shown that Spectre tilings have a form of equivalence with tilings by 9 different hexagons with marked edges and a simple matching rule between these markings, which we call here the \emph{Spectre-hex} tileset,
see \Cref{fig:Spectre-hexs}.
They used it as a way to prove the uniquely hierarchical nature of Spectre tilings, and hence their non-periodicity, associated to a substitution scheme, which also yields tileability.

\begin{remark}
Out of the 9 hexagons, 8 embody one type of tile cluster (depending on the substitution level, a single Spectre, a 9 Spectres cluster, an 8 hexagons cluster, etc.), the 9th another type of cluster (a mystic (odd Spectre with even Spectre), an 8 Spectres cluster, a 7 hexagon cluster, etc.). Two hexagons representing the same cluster are distinguished by the way their \emph{triple points} are laid out on their boundaries, see Figures 4.1, 5.1 and 5.3 in \cite{Spectre}.
\end{remark}

In \Cref{fig:Spectre-hexs}, we marked a preferred vertex with a short black segment on each hexagon. See \Cref{sub:pref} about that choice.

\begin{definition}\label{def:reduction}
  Let us call \emph{reduction} the following transformation: to each tiling with the Spectre-hex tileset, we associate a tiling by regular hexagons marked with a single arrow, by removing all markings and letting the arrow point to the preferred vertex.
\end{definition}

\begin{figure}[htbp]
\begin{center}
\includegraphics[width=11cm]{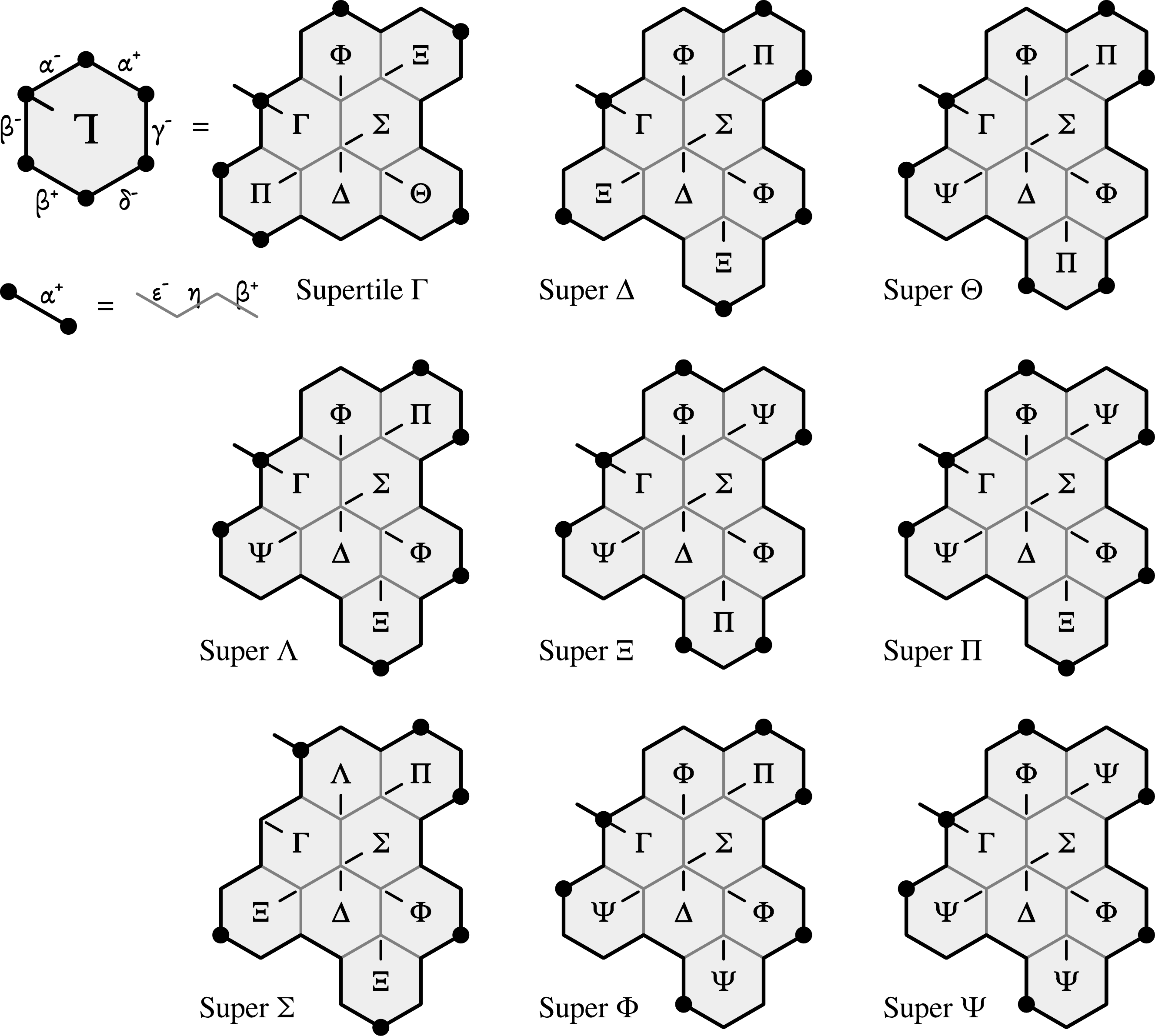}
\end{center}
\caption{Each patch is called a \emph{supertile} and is identified with the \emph{reflection} of a tile.}
\label{fig:5-1}
\end{figure}

Let us call a \emph{triad} a triple of adjacent regular hexagons of the same size and sharing a common vertex.
If we enumerate all triads that the Spectre-hex tileset allows for, and then reduce them as above, we find that there are exactly 16 triads of hexagons with an arrow that appear, up to rotation and translation.
If we label N the vertex to which the arrow points and then, clockwise, the other ones O, T, I, W, E, we get exactly the triads illustrated in \Cref{fig:hvr}, plus the triads OOO and EEE, obtained exclusively from three $\Gamma$ tiles.
However, in whole-plane tilings with the Spectre-hex tileset, $\Gamma$ tiles are always isolated: it was proved in \cite{Spectre}, Theorem 5.1 that in a whole-plane tiling, hexagons group into patches as listed in Figure 5.1 of that article (we redrew this figure for the reader's convenience as \Cref{fig:5-1}), and that points marked with big black dots on that figure must match; this leaves no possibility of two $\Gamma$ tiles in contact.

\begin{remark}
  The remaining 14 do appear in whole-plane tilings since they all appear in sufficiently big patches constructed by iteration of the substitution of \cite{Spectre}, and since each patch obtained by their substitution can be continued into a whole-plane tiling. See \Cref{all-triads-appear}.
\end{remark}

As a consequence (and we do not need the remark above for this):
\begin{proposition}\label{prop:s2w}
  Reduction as in \Cref{def:reduction} is a rotation-invariant local derivation\footnote{See the paragraph following the proposition} from tilings with the Spectre-hex tileset to WE-NOT-I tilings. In particular, the WE-NOT-I rule admits whole-plane tilings.
\end{proposition}

The notion of \emph{rotation-invariant local derivation} was introduced in \cite{BSJ} for tilings and \cite{CS} for tilesets. For the latter it is defined informally as a local and in-place transformation procedure turning any tiling by the first tileset into a tiling by the second tileset.
Formally, one asks for the existence of a map $\phi$ from the set $\cal T$ of tilings $T$ by the first tileset to the set of tilings by the second, such that for any point of the plane, the type, orientation and translation of the tile(s) that contains this point in the tiling associated to $T$ by $\phi$ only depends on what is seen, in the first tiling intersected with the ball centred on the point and of radius $R$ independent of $T$ and of the point and is otherwise independent of $T$. One also asks $\phi$ to commute with rotations.

Two tilesets are called rotation-invariant \emph{mutually locally derivable} when there exist two rotation-invariant local derivations between them, one in each direction, that are mutual inverses.

\begin{proposition}\label{reduc-inj}
  Reduction is injective.
\end{proposition}
\begin{proof}
  We start by proving that one can infer the label of an edge (lowercase Greek letters and their signs) from the sole orientation of the two neighbouring tiles, except for an ambiguous case.

\begin{figure}[htbp]
\begin{center}
\includegraphics[scale=0.5]{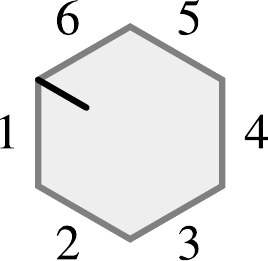}
\end{center}
\caption{Numbering edges of Spectre-hex tiles regardless of their edge labels.}
\label{fig:numbering}
\end{figure}

  For this, we list all possible matching pairs in \Cref{fig:Spectre-hexs}. Start numbering Number the edges from 1 to 6 anticlockwise, starting from the tick mark, as on \Cref{fig:numbering}.
  Since we have four $\alpha^-$ and five $\alpha^+$ there is a priori 20 pairs giving $\alpha$. However, if we disregard the uppercase Greek letter marking each hex and look only at the orientation of its tick mark, we notice that $\alpha^-$ always appears on the same side number, which is edge number 1, while $\alpha^+$ only has two positions, which are numbers 2 and 4. There are thus only 2 cases of mutual hex orientations giving $\alpha$.
  Moreover, each time, the sign\footnote{Each side of the edge has a different sign; the question is which one has the $-$ and which one has the $+$.} of the $\alpha$ has only one possibility since $\{ 1 \} \cap \{2,4\} = \emptyset$.

  Similarly, $\beta^-$ only appears at edge number 6, while $\beta^+$ appears at edges 2, 4 and 5;
  $\gamma^-$ appears at edges 3 and 5, while $\gamma^+$ appears only at edge 1;
  $\delta^-$ appears only on $\Gamma$, at edge 4, and $\delta^+$ only on $\Sigma$, at edge 6;
  $\epsilon^-$ appears only at edge 3 and $\epsilon^+$ at edges 2 and 4;
  $\zeta^-$ appears only on $\Delta$, at edge 6, and $\zeta^+$ only on $\Sigma$, at edge 1;
  $\theta^-$ only appears at edge 5, and $\theta^+$ only at edge 3.
  In the case of $\eta$, which has no sign, it appears only at edge 5.

  We sum this up in \Cref{table:pairs}.

\begin{table}[htbp]
  \centering
  \caption{Numbered edge pairs at which each Greek edge label occurs.}
  \label{table:pairs}
  \begin{tblr}{
    colspec = { l c c },
    hline{1-Z} = {0.3pt},               
    hline{1,Z} = {1pt},       
    hline{2}   = {0.6pt},     
    vline{2,3} = {0.3pt}, 
  }
  $x$ & $x^-$ & $x^+$ \\
  $\alpha$ & 1 & 2, 4 \\
  $\beta$ & 6 & 2, 4, 5 \\
  $\gamma$ & 3, 5 & 1 \\
  $\delta$ & 4 & 6 \\
  $\epsilon$ & 3 & 2, 4 \\
  $\zeta$ & 6 & 1 \\
  $\theta$ & 5 & 3 \\
  $\eta$ & \SetCell[c=2]{c} 5
  \end{tblr}
\end{table}

  It follows that the signs of the labels are never ambiguous, while the only adjacent hex orientation edge number pair that may give more than one label is $\{4,6\}$, which can be associated with either $\beta$ or $\delta$ (with a reversal in their $+$ and $-$ signs between $\beta$ and $\delta$).
 
  So from the reduction of a Spectre-hex tiling, we can deduce the original labels of all edges, and their signs, except maybe for the $\delta$ and $\beta$ edges.

  If we disregard these two specific labels, all 9 original tiles are distinguishable from each other using the remaining labels (we do not even need the signs): see \Cref{fig:Spectre-hexs-2}.
\end{proof}

\begin{figure}[htbp]
\begin{center}
\includegraphics[scale=.4]{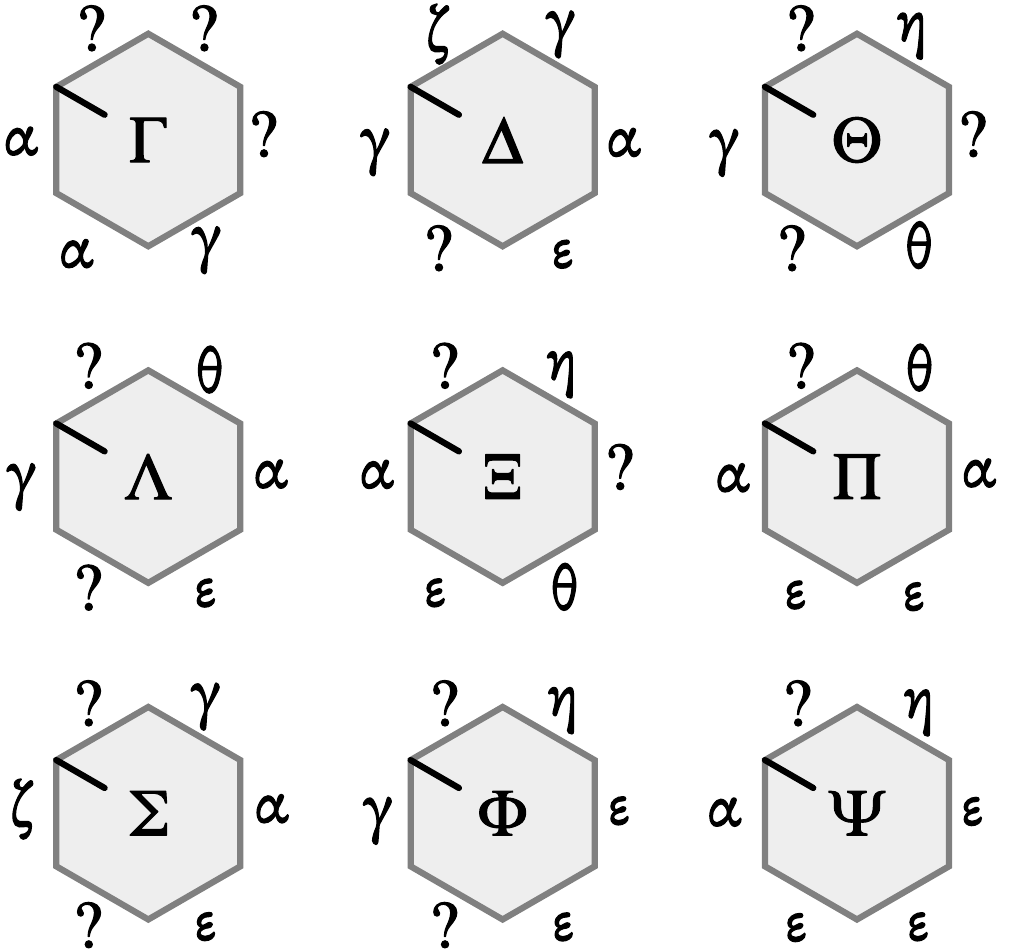}
\end{center}
\caption{Used in the proof of \Cref{reduc-inj}. Copy of \Cref{fig:Spectre-hexs} with the signs removed and a question mark ``?'' to indicate a $\delta$ or a $\beta$. All 9 tiles are distinguishable from each other by these simplified labels.}
\label{fig:Spectre-hexs-2}
\end{figure}

\FloatBarrier

\subsection{From WE-NOT-I to Spectre-hex}\label{sub:w-to-sh}

We start by justifying \Cref{wenoti-compl}, whose statement we recall here for convenience: if we add the reflection of the WE-NOT-I tile and keep the same set of allowed triads (i.e.\ we do not add their reflections to the pool) then there is no whole-plane tiling that contains one or more reflected tiles.

\begin{proof}[Proof of \Cref{wenoti-compl}]
We do not have a clever argument: we proved it with computer searches.
We claim that, respecting the 14 allowed triads and using WE-NOT-I tiles and/or their reflections:
\begin{itemize}
\item there are 62 ways to fill the first corona around a reflected tile;
\item there are 68 ways to fill up to the second corona around a reflected tile;
\item there is no way to fill up to the third corona around a reflected tile.
\end{itemize}
We checked this with two independent searches:
\begin{itemize}
\item the second author asked Claude AI to program and perform the check;
\item the first author used the SAT solver CaDiCaL (in the form of a C++ library) to perform the check. The clauses were written in conjunctive normal form using the Tseytin method and the Sinz method. Each check took approximately 1/60\,s, 1/20\,s and 1/20\,s on a laptop (we estimate the total number of CPU instructions at $10^9$, with a large uncertainty factor).
\end{itemize}
Since a whole-plane tiling contains a 3-corona neighbourhood of any of its tiles, this proves the complement.
\end{proof}

So: \emph{from now on, we only consider tilings with the unreflected WE-NOT-I tile.}

\begin{figure}[htbp]
\begin{center}
\includegraphics[width=12cm]{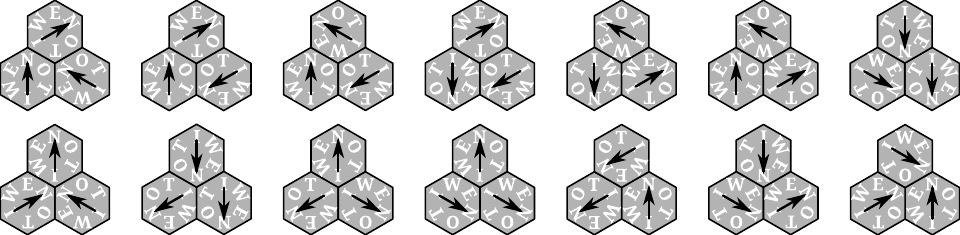}
\end{center}
\caption{The 14 allowed triads, letters and arrows shown}
\label{fig:triads-5}
\end{figure}

The vertex rule says there are, up to rotation and translation, 14 allowed \emph{triads}, i.e.\ arrangements of three hexagons touching at a common vertex.
In \Cref{fig:triads-5} we show them, with an arrow pointing to the N vertex. 

\begin{figure}[htbp]
\begin{center}
\includegraphics[width=12cm]{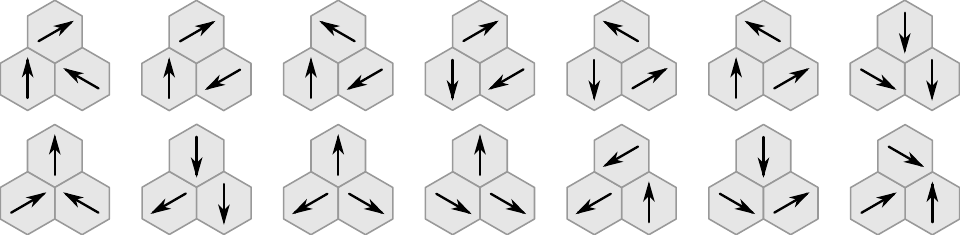}
\end{center}
\caption{The 14 allowed triads, only arrows shown}
\label{fig:triads-6}
\end{figure}

From now on, the pictures show only the arrows,
not the letters, as on \Cref{fig:triads-6}. If we were still using the reflected tile, this would prevent from distinguishing it from the original one.

\FloatBarrier

\begin{figure}[htbp]
\begin{center}
\includegraphics[scale=0.8]{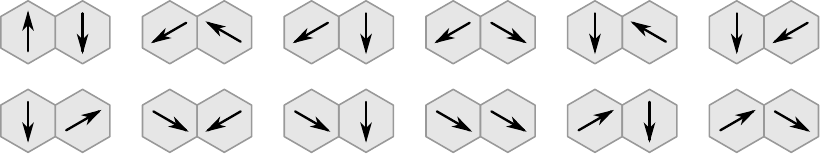}
\end{center}
\caption{All dyads appearing in the triads, up to rotation}
\label{fig:dyads-sans}
\end{figure}

Call a \emph{dyad} an arrangement of two hexagons adjacent along a common edge.
The 14 allowed triads exhibit $14\times 3 = 42$ dyads, of which there are actually exactly 12 kinds up to rotation and translation, shown in \Cref{fig:dyads-sans}.

\begin{figure}[htbp]
\begin{center}
\includegraphics[scale=.4]{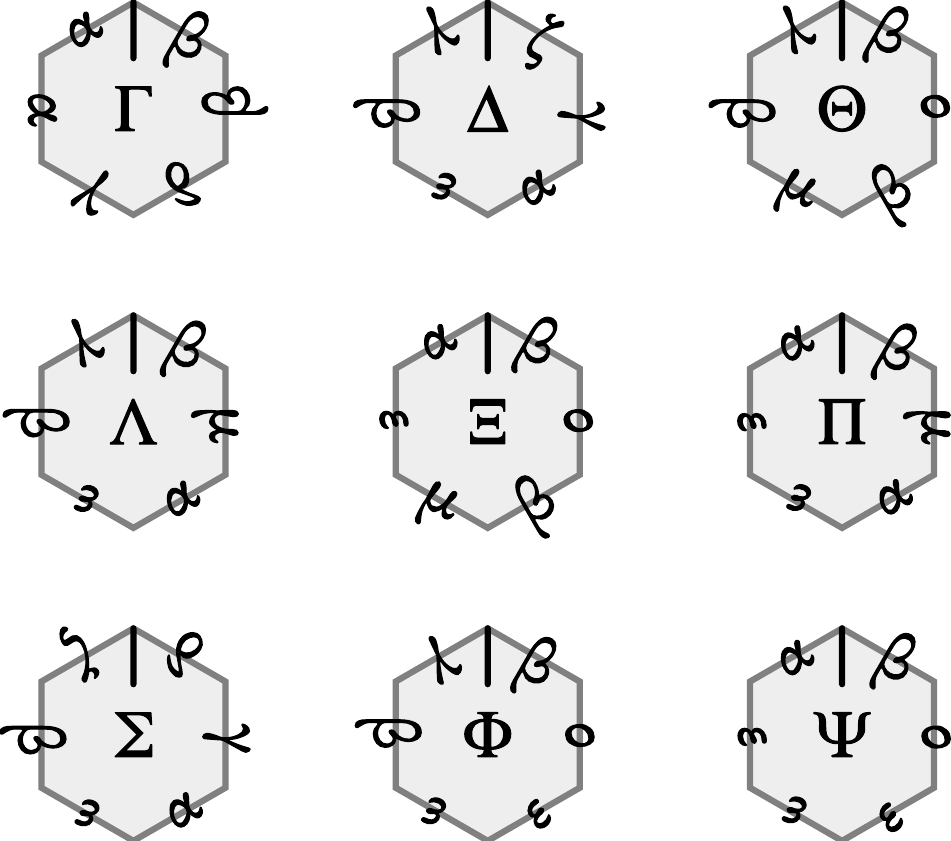}
\end{center}
\caption{Here we rotated each tile of the Spectre-hex tileset of \Cref{fig:Spectre-hexs} by 1/6 turn clockwise, then we removed the $+$ and $-$ signs and instead placed the Greek letter on the edge and rotated it so that its bottom points towards the centre of the hex if the sign was a $-$ and outwards if it was a $+$. The sign-less $\eta$ was replaced by the symmetric $o$. Since $\theta$ was symmetric, we replaced it with $\mu$.}
\label{fig:Spectre-hexs-1}
\end{figure}

Now, to make reading slightly easier, we change the marking of the Spectre-hex tileset to an equivalent one as in \Cref{fig:Spectre-hexs-1}.

\begin{figure}[htbp]
\begin{center}
\includegraphics[scale=0.85]{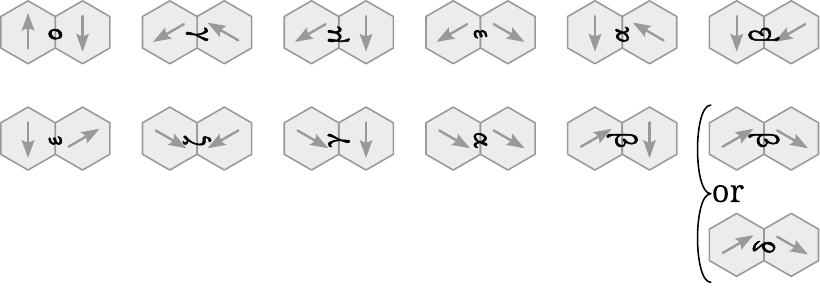}
\end{center}
\caption{Attributing oriented edge markings to dyads}
\label{fig:dyads-letters}
\end{figure}

We are going to associate with each dyad a segment type, labelled $\alpha$, $\beta$, \ldots, $\theta$, together with its orientation as in \Cref{fig:dyads-letters}.
It comes from the study of the proof of \Cref{reduc-inj}.
The last dyad has two possibilities, and we will give a way to choose between the two by examining one more hexagon.
For this, we first need to prove that two specific configurations do not occur in whole-plane tilings.

\begin{figure}[htbp]
\begin{center}
\includegraphics[scale=.8]{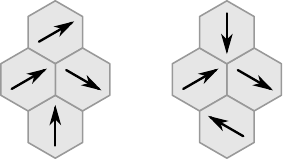}
\end{center}
\caption{Two configurations that do not extend far, see \Cref{ned}}
\label{fig:impo-1}
\end{figure}

\begin{claim}\label{ned}
The two configurations of \Cref{fig:impo-1} have no extension to a whole-plane tiling following the WE-NOT-I matching rule.
\end{claim}

\begin{proof}
  It was checked with a SAT solver (program attached) that neither can extend to the union of the first three coronae around the left hexagon.
\end{proof}

\begin{figure}[htbp]
\begin{center}
\includegraphics[scale=.8]{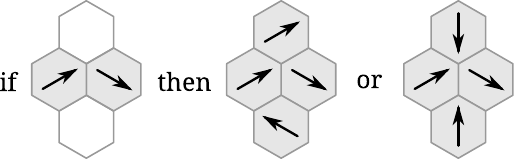}
\end{center}
\caption{See \Cref{ambig-1}}
\label{fig:last-dyad-1}
\end{figure}

\begin{claim}\label{ambig-1}
If we remove the two configurations of \Cref{fig:impo-1},
there remain exactly 2 ways the dyad on the left of \Cref{fig:last-dyad-1} can be extended to the two hexagons above and below the central segment, so as to respect the WE-NOT-I rule at its two vertices.
\end{claim}

\begin{proof}
  Inspection of the 14 triads shows that on the hexagon above, there are exactly two possibilities respecting the rule for the top vertex of the segment, and exactly two for the hexagon below. This gives 4 possibilities. Removing 2, there remain 2 of them.
\end{proof}

\begin{figure}[htbp]
\begin{center}
\includegraphics[scale=.8]{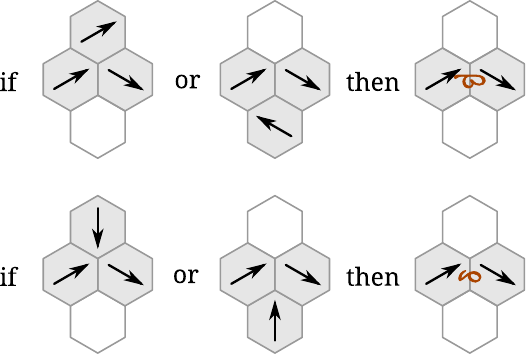}
\end{center}
\caption{Rule to associate an edge label in the last case of \Cref{fig:dyads-letters}}
\label{fig:last-dyad}
\end{figure}

Knowing this, for any whole-plane tiling respecting the WE-NOT-I rule, we can also unambiguously associate a label with the edges appearing in the last dyad of \Cref{fig:dyads-letters} by looking at any of the hexagons in contact at one point of the edge, as in \Cref{fig:last-dyad}.

\begin{figure}[htbp]
\begin{center}
\includegraphics[width=12cm]{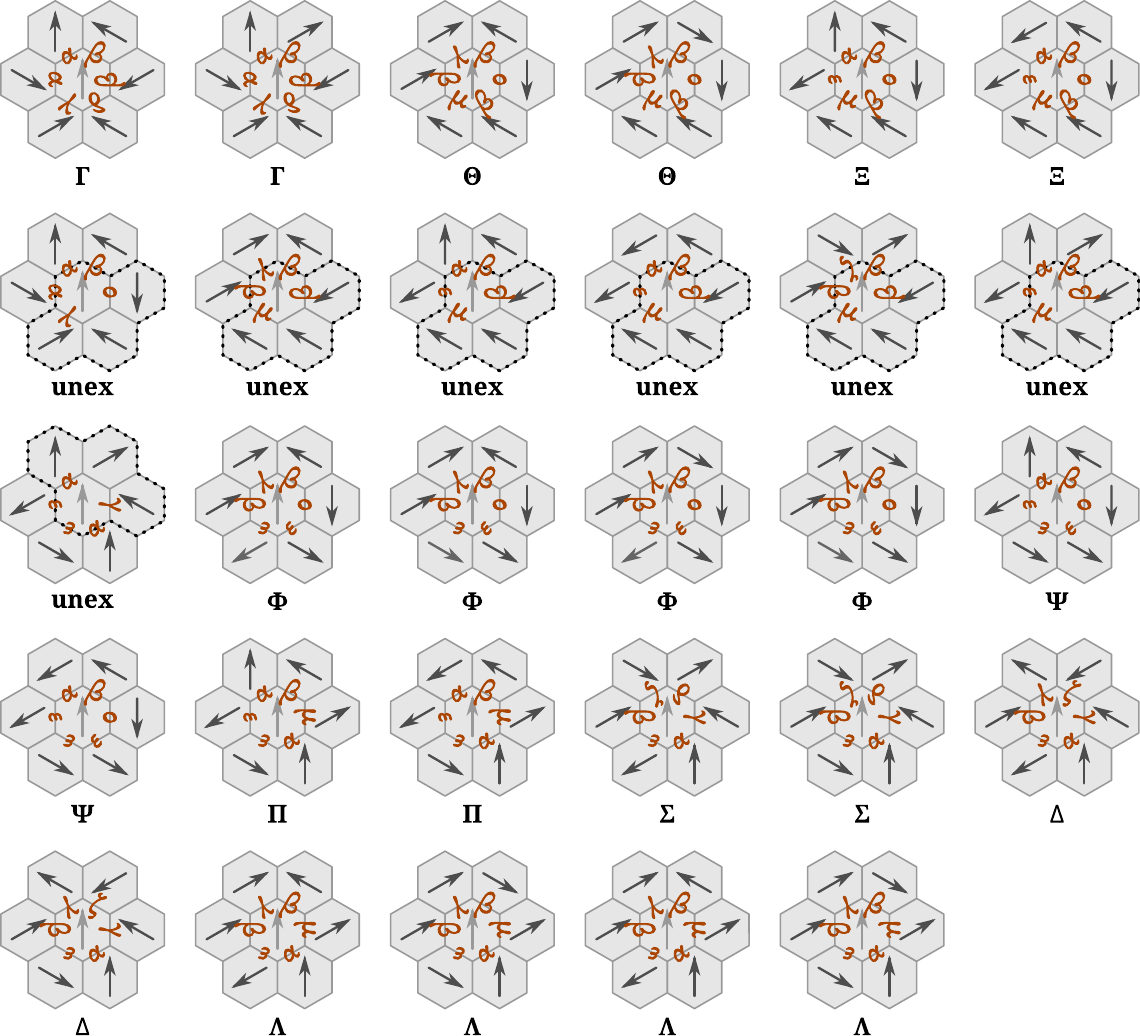}
\end{center}
\caption{All the possible first coronae around a given tile pointing up, where \emph{unex} stands for unextendable (we do not claim that the other coronae all extend to the whole plane). See \Cref{c-29,oa-to-s}.}
\label{fig:1st-coro}
\end{figure}

\begin{claim}\label{c-29}
Place an initial tile with its arrow pointing up vertically.
Then there are exactly 29 ways to fill the first corona around it, listed in \Cref{fig:1st-coro}.
\end{claim}

\begin{proof} 
  This was independently: 
  \begin{itemize}
    \item checked by hand by the first author, 
    \item checked using a SAT solver (program attached) by the first author,
    \item checked using Claude AI by the second author.
  \end{itemize}
\end{proof}

\begin{claim}\label{oa-to-s}
Out of the 29 possibilities of \Cref{fig:1st-coro}, the seven marked \emph{unex} contain a configuration from \Cref{fig:impo-1}, highlighted with a dashed line. These possibilities thus do not occur in whole-plane tilings respecting the WE-NOT-I rule.
All the other ones give a well-defined oriented labelling of the edges, which corresponds to exactly one of the 9 hexagons of the Spectre-hex tileset in exactly one orientation (see \Cref{fig:Spectre-hexs}).
\end{claim}

\begin{figure}[htbp]
\begin{center}
\includegraphics[width=11cm]{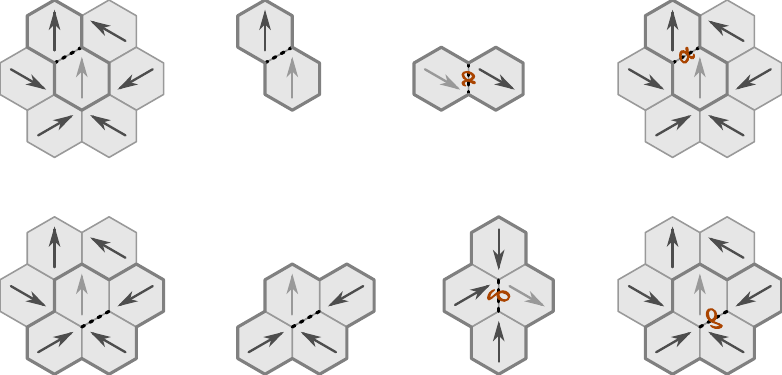}
\end{center}
\caption{Here we determine which label to put, using the chart in \Cref{fig:dyads-letters}, on two particular edges, shown here with a dotted black line, of the central hexagon in the configuration that is top left in \Cref{fig:1st-coro}. To determine the second one (bottom row) we had to take a 4 hex neighbourhood of the edge and use \Cref{fig:last-dyad} because looking only at the two adjacent hexagons we fall in the indeterminate case (last case of \Cref{fig:dyads-letters}).}
\label{fig:chk-ex}
\end{figure}

\begin{proof}
  For the 7 with an dashed outline, this is immediate.
  The 22 remaining ones are easily checked by hand. 
  We detail here how we determine the labels for two particular edges of one of them in \Cref{fig:chk-ex}.
  Uniqueness of the oriented edge marking follows from the previous claims.
  Uniqueness of the hexagon marking and orientation follows from inspection of the list of \Cref{fig:Spectre-hexs}.\footnote{In this list, if two rotated pieces have the same markings at the same edges, then they are the same piece (no two different pieces have the same number of $\alpha$, $\beta$, etc) in the same orientation (no piece has a rotational symmetry in its marking).}
\end{proof}

\FloatBarrier

\begin{figure}[htbp]
\begin{center}
\includegraphics[scale=1]{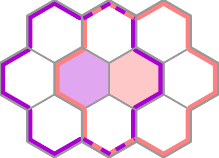}
\end{center}
\caption{See the proof of \Cref{prop:w2s}.}
\label{fig:superpo}
\end{figure}

\begin{proposition}\label{prop:w2s}
  There is a rotation-invariant local derivation from WE-NOT-I tilings to tilings with the Spectre-hex tileset. In particular, the WE-NOT-I rule admits no periodic tiling.
\end{proposition}
\begin{proof}
  For a whole-plane WE-NOT-I tiling, the chart of \Cref{fig:1st-coro} unambiguously attributes a lowercase Greek label to each edge and an uppercase Greek label to every hexagon, which results in an unambiguous identification with pieces of the Spectre-hex tileset of \Cref{fig:Spectre-hexs-1}, with an orientation thereof such that the arrow points to the tick mark.
  In this process we need only inspect the first corona around the hexagon and it is, by nature, rotationally invariant.

  Also, any two adjacent hexagons share on their common edge the same edge marking in the same orientation.
  Indeed, it is either deduced solely from the orientations of the two hexagons, or, in one particular case, from the orientations of the 4 hexagons around the edge.
  Since this group of 4 hexagons is contained in the 1-corona neighbourhoods of each of the two hexagons (see \Cref{fig:superpo}), they yield the same label.
  
  Hence the obtained tiling respects the matching rules of Spectre-hex.

  In particular, since the Spectre-hex tileset tiles but only non-periodically, the same holds for the WE-NOT-I monotile.
\end{proof}

With \Cref{prop:s2w,prop:w2s}, we have proved the first part of \Cref{thm:wenoti}.

\begin{proposition}\label{prop:mld}
  The WE-NOT-I monotile and the Spectre-hex tileset are rotation-invariant mutually locally derivable.
\end{proposition}
\begin{proof}
  It is enough to check that the two local derivations we defined are mutual inverses.

  If one starts from a whole-plane WE-NOT-I tiling and applies the local derivation to Spectre-hex that we defined, one immediately sees by inspection of \Cref{fig:1st-coro} that for any initial tile $T$, the orientation of the Spectre-hex tile $T'$ at the same place is so that the tick mark (see \Cref{fig:Spectre-hexs-1}) is at the same corner as the corner pointed to by the arrow on $T$.
  So if we apply the reduction of \Cref{sub:sh-to-w}, the Spectre-hex tile $T'$ will give back a WE-NOT-I tile in the exact same orientation as $T$.

  We have just proved that the composition of the local derivation above followed by reduction is the identity.
  We checked in \Cref{reduc-inj} that reduction is injective. It implies that the composition in the reversed order is the identity too.
\end{proof}

\subsection{Unique hierarchy}\label{sub:uh}

It was proved in \cite{Spectre} that any tiling with the Spectre-hex tileset is uniquely hierarchical in the following sense: every tiling uniquely partitions into a tiling by the clusters of \Cref{fig:5-1}, where 8 of the clusters are only distinguished by the position on their boundaries of the triple points (points where three patches meet). These clusters only tile, up to a homeomorphism, as the reflection of the original tileset: there is a marking of the edges by $\alpha^+$, etc., such that in a whole-plane tiling by the clusters respecting the position of the triple points, the edges must match an $\alpha^+$ with an $\alpha^-$, etc.
Finally there is a bijection between the 9 reflected patches and the 9 original tiles, with in each case a homeomorphism between the reflected patch and the tile, matching their labels. The WE-NOT-I monotile follows exactly the same hierarchy: we justify this below using the fact that the local derivations are very tight.

\begin{figure}[htbp]
\begin{center}
\includegraphics[width=12cm]{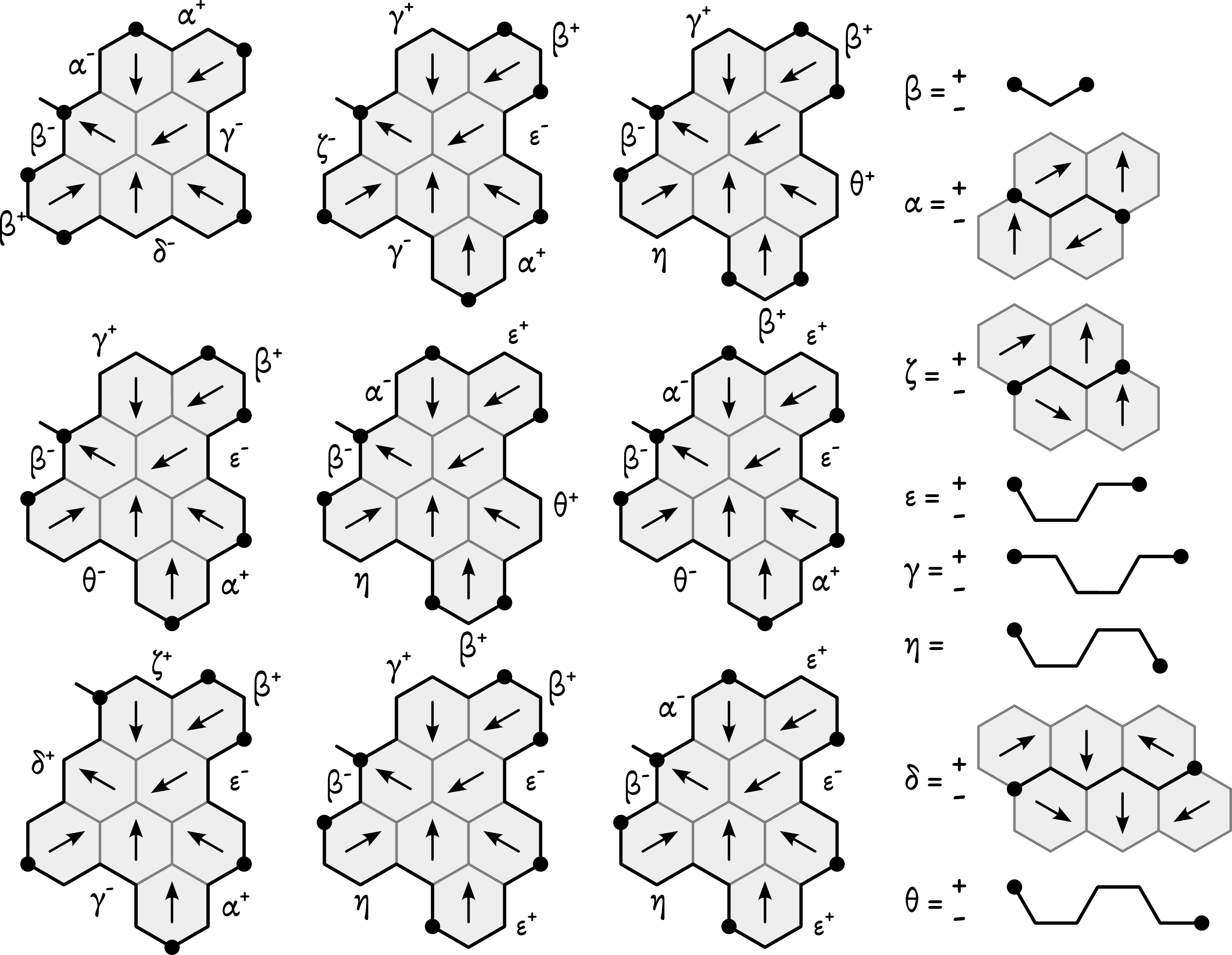}
\end{center}
\caption{Identifying (unoriented) labels from the shape of the boundaries of clusters between triple points, and possibly from the orientation of nearby tiles.}
\label{fig:cluster-bdy}
\end{figure}

Consider a WE-NOT-I tiling $T$. We saw in \Cref{prop:mld} that $T$ is the reduction of a unique Spectre-hex tiling $T'$. Since reduction is done independently for each hexagon, the clusters into which a Spectre-hex tiling partitions remain clusters into which the reduced WE-NOT-I tiling partitions too, and the triple points are exactly the same.

Conversely, for any partition of $T$ into such clusters (respecting the arrow orientation and the triple point position), we can replace each hexagon in each cluster by a Spectre-hex according to \Cref{fig:5-1}, such that the marked corner of each Spectre-hex tile is the same as the corner pointed to by the arrow of the tile of $T$ at the same place.
We claim this will give a valid Spectre-hex tiling: indeed by inspection of \Cref{fig:cluster-bdy} it turns out the shape of the cluster boundary between two marked points uniquely determines their labels and, possibly inspecting nearby tiles, the orientation of their arrows determines which side bears a $+$ sign and which a $-$ sign (remembering that $\eta$ does not need a sign).
This label system coincides with the reflection of the label system of \Cref{fig:Spectre-hexs} as in Figure~5.1 in \cite{Spectre}.

So $T$ has a unique way of partitioning into the clusters of \Cref{fig:cluster-bdy} with the marked triple points.
Once this is done, since the tiling with these patches is completely equivalent to a Spectre-hex tiling, unique hierarchy follows.

\subsection{Side notes}

\subsubsection{About the choice of the arrow}\label{sub:pref}

\begin{figure}[htbp]
\begin{center}
\includegraphics[width=12cm]{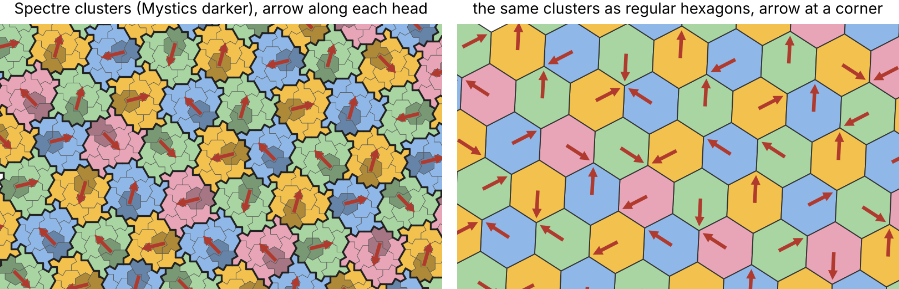}
\end{center}
\caption{See \Cref{sub:pref}}
\label{fig:origin}
\end{figure}

Initially, the second author, Ortwin Schenker, had drawn an arrow on each mystic in the decomposition into Spectre S8 and S9 clusters of some extract of a tiling, as shown on the left of \Cref{fig:origin}.
This decomposition was shown in \cite{Spectre} to be homeomorphic to a tiling by regular hexagons.
Ortwin then transferred the arrows to the hexagons and identified 14 different triads up to rotation.

One would like the transfer to be coherent in the following sense: the Spectre clusters come in 6 orientations and 2 shapes; each time two clusters have orientations that differ by some multiple of 1/6 turn, the arrow on the corresponding hexagons should have orientations that differ by the same amount.
This amounts to applying a common rotation to the orientation of each arrow in the left panel of \Cref{fig:origin} when transferred to the right panel.
It turns out that the arrows point to the lower right corner of each hexagon of Figure 4.2 of \cite{Spectre} (see \Cref{fig:Spectre-hexs} in the present article).

For the present article we chose to reverse all arrows and have them point to the base of the mystics, for several reasons, one being that the triple point on the base of the mystic (this concerns the S8 cluster and 7 of the 8 marked S9 clusters) plays a more special role than the others.

\subsubsection{The 14 triads do appear}\label{all-triads-appear}

\begin{figure}[htbp]
\begin{center}
\includegraphics[width=12cm]{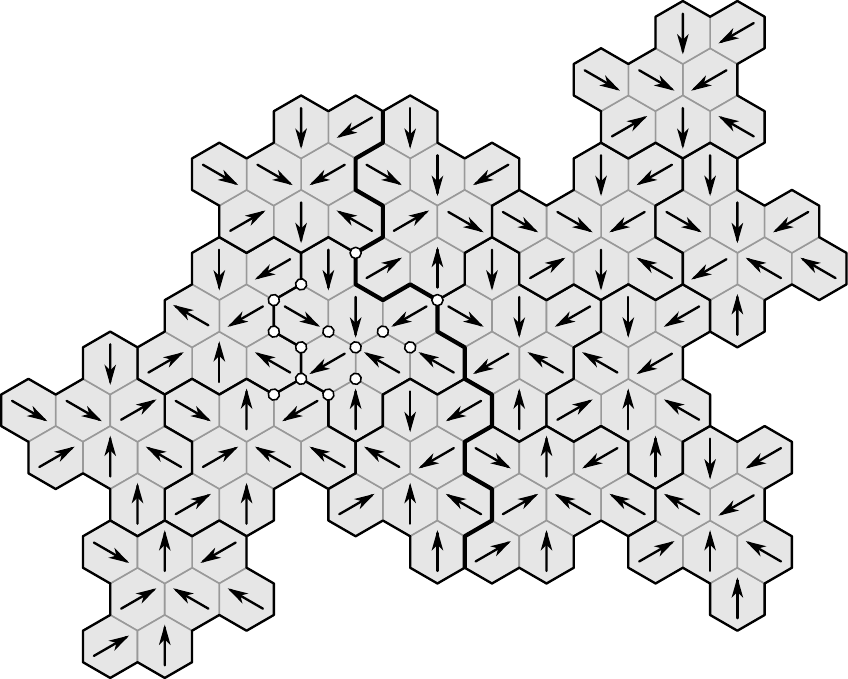}
\end{center}
\caption{Reduction to WE-NOT-I of a patch of Spectre-hex tiling.
The 14 white dots show centres of triads where the 14 types appear.
The Spectre-hex patch was obtained by gluing together a second order $\Gamma$ patch on the left and a second order $\Sigma$ patch on the right, as they appear in any third order patch.
Interestingly, two of the triads do not appear in second order patches.
}
\label{fig:14do}
\end{figure}

In \cite{Spectre}, a substitution method is defined that takes a tiling of a simply connected region by the Spectre-hex tileset and gives a tiling of a bigger region, where every hex has been replaced by one of the first order patches of Figure 5.1 in \cite{Spectre} (see \Cref{fig:5-1} here), and the patches have been translated around so as to fit.
Let us call $n$-th order patches those obtained by applying this substitution $n$ times to each of the 9 hexagons of the tileset. There are thus nine $n$-th order patches, bearing the same label as the hexagon they are born from.
It was proved in \cite{Spectre} that any whole-plane Spectre-hex tiling must contain clusters of any order $n$.
All those clusters contain a cluster of order $n-1$ of type $\Gamma$ adjacent to one of type $\Sigma$, in specific relative orientations as seen in \Cref{fig:5-1}.
If we take this arrangement for $n=3$ and apply to it the reduction process of \Cref{def:reduction}, this gives \Cref{fig:14do}.
One sees that all 14 triad types appear there (compare with \Cref{fig:triads-6}).

Notably, 8 of the $n$-th order clusters give the same reduction, while the last one ($\Gamma$) gives a subset.
Also, the reduction of order $2$ clusters misses the two triads on the thickest line in \Cref{fig:14do}: III and WWW.

\FloatBarrier

\subsection{Acknowledgements for \Cref{sec:vertex}}

The attention of the second author, Ortwin Schenker, was attracted to vertex rules by Walter Trump.

AI use: Ortwin discussed with Gemini 3, then with Claude AI to obtain a preliminary proof of aperiodicity by proving the WE-NOT-I rule forces the same marked clusters as \Cref{fig:5-1}. In this article we show a more direct approach that avoids AI assistance.
He also asked Claude AI to provide a choice of labelling with letters for which many of the triads form English words.
The fact that it reads WE-NOT-I seems accidental.
As is the fact that compasses needles point to N, as on our marked hex.

The first author, Arnaud Chéritat, used Google Search AI for programming tips, in the same way as described in \Cref{ack:2}.

We used Mistral AI and Claude AI to correct typos, grammar, and language style in a few places. Claude could not refrain from signalling a few math typos too.

\section{Edge rules}\label{sec:edge}

\subsection{Definitions}\label{sub:def}

Consider a hexagon with sides labelled A, B, C, D, E and F in clockwise order.
An \emph{edge rule}, here simple called a \emph{rule}, is a set of pairs of letters of sides that are allowed to face each other: AB means the A-side of a hexagon can face a B-side of the adjacent hexagon.
The rule is symmetric: BA means the same thing, because we do not wish to choose a particular order between the two hexagons; AA means that A can face A.
The hexagons may or may not be reflected, depending on the problem we want to look at (this has to be specified).
The edges keep their labels during reflection.
Since there are $6\times 7/2 =21$ pairs, we have $2^{21} = \textbf{\num{2097152}}$ different edge rules.
We denote by $\cal R$ the set of all edge rules.

We say that a rule \emph{tiles} if there is a whole-plane tiling by the hexagon, respecting the rule.
Otherwise we call it a \emph{non-tiler}.
We say it is a \emph{periodic tiler} if there is a whole-plane tiling which is invariant under a non-trivial translation. A classical argument shows that there is then a (possibly different) tiling that respects that rule and is invariant under two linearly independent translations.
For a given rule, the category it belongs to may depend on whether or not reflection is allowed.

There is a relabelling symmetry under which many properties of the rules are preserved, including non-tiler and periodic tiler.
More precisely the dihedral group $D_6$, with 12 elements, acts on the letters and hence on the rules.
Taking this into account, we have \textbf{\num{178200}} rules up to this action (nearly 12 times less), i.e.\ classes.
We can speak of non-tiler and periodic tiler for rule classes: if one rule $R$ is a non-tiler (resp.\ periodic tiler) then its whole class $[R]$ is.

The whole set of rules (without the action of the dihedral group) bears a \emph{partial order}. Indeed, a rule is a subset of the set $\cal P$ consisting of the 21 pairs; given two rules $R_1$ and $R_2$, if, as sets, the first one is contained in the second one, we may write $R_1 \leq R_2$. Actually we will just write $R_1\subset R_2$.

What is interesting is that, if $R_1\subset R_2$ then any tiling for $R_1$ is a tiling for $R_2$.
Under this condition, having fixed whether or not reflections are allowed, if $R_1$ tiles then $R_2$ tiles. In other words, if $R_2$ is a non-tiler then $R_1$ is a non-tiler.
Still under the condition $R_1\subset R_2$, if $R_1$ is a periodic tiler then $R_2$ is a periodic tiler.

We define a partial ordering on the quotient $D_6\backslash\cal R$ as follows: $[R_1]\leq [R_2]$ if and only if $R_1\subset g\cdot R_2$ for some $g\in D_6$.
In other words, the class of $R_1$ is less than or equal to the class of $R_2$ if and only if, up to relabelling by a rotation or axial symmetry, $R_2$ contains $R_1$.

The property above extends to rule classes: if $[R_1]\leq [R_2]$ and $[R_1]$ tiles periodically then $[R_2]$ tiles periodically while if $[R_2]$ is a non-tiler then $[R_1]$ is a non-tiler (we still fix whether or not reflections are allowed).

The set of non-tiling rules (or rule classes) is completely characterised by its set of maximal elements, which is much smaller.
In particular, if the number of maximal elements is small and their list is known, checking whether a rule is a non-tiler has low computational cost and small memory footprint.

The same holds for the set of periodic tilers, with minimal elements.

Finally, a rule is called \emph{aperiodic} if it tiles but admits no periodic tiling (i.e.\ is not a periodic tiler).

\medskip

We use a nomenclature for quick reference to edge rules.
We order the pairs lexicographically. When a pair has two representatives, like AB and BA, we only use the one with lowest lexicographic rank. Thus the order on the set of pairs is: AA, AB, AC, \ldots, AF, BB, BC, \ldots, BF, CC, \ldots, CF, \ldots.
Number these pairs $0$ for AA, $1$ for AB, etc.\ up to $20$ for FF. 
The \emph{code} of a rule is the integer number (possibly $0$) whose binary expansion has a $1$ at place $k$ exactly when pair number $k$ is allowed.
The set of codes is the set of integers from $0$ to $2^{21}-1$, inclusive.
For instance the rule allowing edge A to match with any other edge (pair indexes 0 to 5) and allowing moreover the pairs BE (index 9) and CF (index 14) has code written in binary: 00000\,01000010\,00111111, or \num{16959} in base 10 (it would make sense to use hexadecimal but we will not).

For a rule class, we use as a nomenclature the lowest code of its elements.
For instance, the example rule above has 6 rules in its class, and has the lowest code.

\subsection{Statements}

\begin{theorem}[no reflection]\label{thm:r}
  Every rule is a periodic tiler or a non-tiler, i.e.\ there is no aperiodic rule.
  The set of non-tiling rule classes has \num{93792} elements, of which \num{300} are maximal.
  The set of periodic tiler rule classes has \num{84408} elements, of which \num{73} are minimal.
\end{theorem}

\begin{theorem}[reflection allowed]\label{thm:c}
  Every rule is a periodic tiler or a non-tiler, i.e.\ there is no aperiodic rule.
  The set of non-tiling rule classes has \num{43611} elements, of which \num{81} are maximal.
  The set of periodic tiler rule classes has \num{134589} elements, of which \num{58} are minimal.
\end{theorem}

Complements:

Among the 58 minimal periodic tilers (reflection allowed), 8 of them also admit tilings without reflection, and remain of course minimal.

Among the 300 maximal non-tilers (no reflections), 3 of them remain non-tilers if we allow reflections, and remain maximal.

\Cref{table:coro-stats} gives the number of non-tiling rules and rule classes, as a function of the maximal number of coronae that can be filled around a given tile.

\begin{table}[htbp]
  \centering
  \caption{Non-tiling rules}
  \label{table:coro-stats}
  \begin{tblr}{
    colspec = { c r r c r r },
    hline{2-Y} = {1-3,5-6}{0.3pt},               
    hline{2,Y} = {1-3,5-6}{1pt},       
    hline{3}   = {1-3,5-6}{0.6pt},     
    vline{2,3,6} = {0.3pt}, 
  }
   & \SetCell[c=2]{c} no reflections &  &  & \SetCell[c=2]{c} reflections allowed &  \\
  {max \\ coronae} & {rule \\ classes} & \SetCell{c} rules & & {rule \\ classes} & \SetCell{c} rules\\
  0 & \num{60276} & \num{709393} & & \num{28712} & \num{335782} \\
  1 & \num{28864} & \num{344457} & & \num{11147} & \num{132528} \\
  2 & \num{3495} & \num{41910} & & \num{3304} & \num{39636} \\
  3 & \num{938} & \num{11256} & & \num{438} & \num{5256} \\
  4 & \num{161} & \num{1932} & & \num{1} & \num{12} \\
  5 & \num{41} & \num{492} & & \num{7} & \num{84} \\
  6 & \num{6} & \num{72} & & \num{0} & \num{0} \\
  7 & \num{6} & \num{72} & & \num{2} & \num{24} \\
  8 & \num{1} & \num{12} & &  & \\
  9 & \num{4} & \num{48} & &  & \\
  total & \num{93792} & \num{1109644} & & \num{43611} & \num{513322}
  \end{tblr}
\end{table}

If a rule is randomly drawn with uniform probability, then it has approximately 75.5\% chance of being able to tile the plane with reflections and 47.1\% without reflection.

\subsection{Methodology}\label{sub:metho}

A list of the \num{178 200} rule classes was created on the computer, with their minimal representatives and \emph{status}.
The initial status of each was \emph{to do}, meaning still undetermined.

An interactive applet was written to lay out tiles with their markings, determine their touching edge pairs (hence the smallest rule allowing them), and compare it with a given matching rule.

Consider for instance a tiling for which all hexagons are in identical orientation and reflection state. Its minimal matching rule is AD, BE, CF, whose class consists of only one rule.
There are $2^{18} = \num{262144}$ rules that contain it, which come in \num{22668} classes.
We changed the status of these classes to \emph{periodic}.

We repeated this with a few simple periodic tilings chosen for their small number of pairs in their rules, bringing the number of rule classes marked \emph{periodic} to already \num{74495}.

We then identified non-tiling rules. Obviously, any rule with a letter not matching any other (including itself) is a non-tiler. This covers \num{15552} classes. Of the remaining rule classes, \num{25442} resp.\ \num{4622} have a corner that cannot be filled, with reflection disallowed resp.\ allowed.
We then ran a basic tree search to see if a first corona could be filled, and found that it was impossible for \num{19282} resp.\ \num{8538} more classes (so there are already \num{60276} resp.\ \num{28712} that cannot fill a first corona).

We then algorithmically searched, in the remaining rule classes, for a minimal element and a maximal element, not necessarily unique, for the partial order presented in \Cref{sub:def}.
For them, we tried to see if they could tile periodically (by hand, on the applet) or checked with a SAT solver if they failed to cover a certain number of coronae around them.
It is not our idea to use SAT solvers: the idea has been around for some time and Kaplan used it successfully to study Heesch numbers in \cite{Kaplan}. Some impressive results were obtained before without this technique, see for instance \cite{Meyers}.

As the process went on, the list of remaining cases decreased, and at some point it often became difficult to find by hand the periodic pattern.
We started having the SAT solver output a solution (patch) for an $n$-corona neighbourhood of a hexagon for a value of $n$ that depended on the case, between 8 and 20.
Then a visual inspection sometimes revealed some periodic pattern in a subset of the patch, sometimes with a modification required.
For a given rule that tiles periodically, one may try to minimise the size of the fundamental domain, in diameter or in number of hexagons. However, we did not try to do that.
Some of the fundamental domains found are quite large and we do not know whether they can be decreased.

Some cases took much longer to check than others, the longest being rule \num{179959} in the no-reflection case, for which the initial SAT solver library had not finished a 10-coronae neighbourhood check after several hours. 
This motivated the switch to another SAT solver, called CaDiCaL, and to push the optimisation level to the maximum in the C++ compiler options (GNU Compiler Collection). With this setup, the computation concluded negatively in 119\ s on a laptop, for which a very crude estimate gives an order of $10^{12}$ elementary CPU operations (each SAT check is single-threaded).

In the end, the list of elements marked \emph{to do} decreased to 0 elements, which meant every rule class was classified as either periodic or non-tiler.
Once this was done, we determined a list of all minimal elements, for the partial order induced by inclusion, of the rule classes that tile, and all maximal elements of the rule classes that do not tile, and these sets turned out to be much smaller than the whole set of rule classes.

In addition, we re-ran the coronae checks with CaDiCaL on all non-tiler cases, since this goes fast enough, which gave for each the maximal number of coronae that can be filled around a given tile.

\subsection{Proof}

\subsubsection{Structure of the proof}\label{pf2}

Consider the following subsets of the set $D_6\backslash\cal R$ of all rule classes:
\begin{itemize}
  \item $T_c$ those that can tile periodically, reflections not allowed;
  \item $N_c$ those that cannot tile, reflections not allowed;
  \item $T_r$ those that can tile periodically, reflections allowed;
  \item $N_r$ those that cannot tile, reflections allowed.
\end{itemize}
The index $c$ stands for \emph{chiral} while $r$ stands for \emph{reflection}.
Consider:
\begin{itemize}
  \item the set $\min(T_c)$ of minimal elements of $T_c$;
  \item the set $\max(N_c)$ of maximal elements of $N_c$;
  \item the set $\min(T_r)$ of minimal elements of $T_r$;
  \item the set $\max(N_r)$ of maximal elements of $N_r$.
\end{itemize}

The search of \Cref{sub:metho} produced 4 lists of rule classes $L_{{\min},T,c}$, $L_{{\max},N,c}$, $L_{{\min},T,r}$, $L_{{\max},N,r}$ that we consider here as \emph{hypothetically} equal to $\min(T_c)$, $\max(N_c)$, $\min(T_r)$, $\max(N_r)$ and which we list in \Cref{sub:data}.
To prove \Cref{thm:c,thm:r}, it is enough to (in no particular order):
\begin{enumerate}
\item\label{check-incl} Check the inclusions $L_{{\min},T,\ldots} \subset T_{\ldots}$, $L_{{\max},N,\ldots} \subset N_{\ldots}$, for $\ldots = c$ or $r$,
i.e.\ that each element of $L_{\min,T,\ldots}$ can tile periodically, and that each element of $L_{\max,N,\ldots}$ cannot tile.
\item\label{check-card} Prove that every rule class is either contained in an element of $L_{{\max},N,\ldots}$ or contains an element of $L_{{\min},T,\ldots}$,
\item\label{check-min} Check that no two distinct elements of $L_{\min,T,\ldots}$ are comparable and that no two distinct elements of $L_{\max,N,\ldots}$ are comparable.
\end{enumerate}

\Cref{check-min} is easily and very quickly checked by computer, since there are few elements in the sets $L_{\ldots}$ (the biggest of the four has 300).

For \Cref{check-card} we used a brute-force approach\footnote{It still took only \qty{1}{\second} with a check performed by a JavaScript program.} and checked, for each rule class, whether it was contained in an element of $L_{\max,N,\ldots}$ or contained an element of $L_{\min,T,\ldots}$, modulo the action of $D_6$.

A JavaScript program took care of these two steps. It turned out finish in a short enough time, about \qty{50}{\second} for the case without reflection and \qty{10}{\second} with so that we did not turn to a lower level language nor tried to optimise the check.

For \Cref{check-incl}, we ran a corona check on elements of $L_{\max,N,\ldots}$ (for a total of about $10^{13}$ CPU instructions); for $L_{\min,T,\ldots}$ we used a list of fundamental domains and lattice generators also given by the search of \Cref{sub:metho}, and fed each to a program that confirms it respects the rule.

The program source code for these checks can be found in the accompanying folders.

Let us note that, though \emph{confirming} that the lists work as described here is done quickly, \emph{determining} the lists, with the method described in \Cref{sub:metho}, took us more time.

\subsubsection{Minimal and maximal rule lists}\label{sub:data}

We record here the lists mentioned in \Cref{pf2}.

\medskip

$L_{\min,T,c} =$ \texttt{\footnotesize [\num{16904}, \num{ 25880}, \num{ 65696}, \num{ 68671}, \num{ 68729}, \num{ 73073}, \num{ 73080}, \num{ 73276}, \num{ 81264}, \num{ 86562}, \num{ 87152}, \num{ 95538}, \num{ 101949}, \num{ 101950}, \num{ 102012}, \num{ 109665}, \num{ 109688}, \num{ 113776}, \num{ 126259}, \num{ 126262}, \num{ 130869}, \num{ 145204}, \num{ 147387}, \num{ 178105}, \num{ 182834}, \num{ 182865}, \num{ 183955}, \num{ 183985}, \num{ 193203}, \num{ 194165}, \num{ 194166}, \num{ 194195}, \num{ 194418}, \num{ 196212}, \num{ 204338}, \num{ 204405}, \num{ 204660}, \num{ 207992}, \num{ 210548}, \num{ 225649}, \num{ 227449}, \num{ 233011}, \num{ 237365}, \num{ 267377}, \num{ 269601}, \num{ 269680}, \num{ 275824}, \num{ 302910}, \num{ 308321}, \num{ 308401}, \num{ 311361}, \num{ 311654}, \num{ 311718}, \num{ 311780}, \num{ 313890}, \num{ 315173}, \num{ 316656}, \num{ 318758}, \num{ 325029}, \num{ 380183}, \num{ 388390}, \num{ 407473}, \num{ 433788}, \num{ 433970}, \num{ 455331}, \num{ 466038}, \num{ 466230}, \num{ 472166}, \num{ 472199}, \num{ 479606}, \num{ 480411}, \num{ 480455}, \num{ 518242}]}

\medskip

$L_{\max,N,c} =$ \texttt{\footnotesize [\num{1486199}, \num{1424853}, \num{1416659}, \num{1416291}, \num{1415639}, \num{1415527}, \num{1415287}, \num{962403}, \num{962275}, \num{957673}, \num{953725}, \num{953723}, \num{953579}, \num{895359}, \num{888691}, \num{888183}, \num{888171}, \num{847275}, \num{846267}, \num{833789}, \num{831475}, \num{831419}, \num{830971}, \num{830847}, \num{830719}, \num{830199}, \num{830143}, \num{826605}, \num{825849}, \num{761457}, \num{757111}, \num{736113}, \num{653941}, \num{649847}, \num{649590}, \num{646005}, \num{642931}, \num{641911}, \num{605045}, \num{515434}, \num{515182}, \num{514426}, \num{514174}, \num{511094}, \num{507182}, \num{506978}, \num{506175}, \num{505971}, \num{501215}, \num{501119}, \num{499566}, \num{499309}, \num{498802}, \num{498559}, \num{497631}, \num{497519}, \num{495477}, \num{495469}, \num{494970}, \num{494966}, \num{490594}, \num{489571}, \num{489411}, \num{489287}, \num{488907}, \num{488783}, \num{482413}, \num{481647}, \num{480663}, \num{480367}, \num{474226}, \num{471935}, \num{458631}, \num{458405}, \num{458127}, \num{458007}, \num{457966}, \num{457903}, \num{456958}, \num{456895}, \num{456609}, \num{455414}, \num{454561}, \num{454122}, \num{454059}, \num{453876}, \num{453114}, \num{453051}, \num{452988}, \num{452013}, \num{451836}, \num{450026}, \num{449654}, \num{449018}, \num{448955}, \num{448421}, \num{448118}, \num{447917}, \num{447915}, \num{442331}, \num{442327}, \num{442282}, \num{442090}, \num{442027}, \num{441823}, \num{441774}, \num{441662}, \num{441526}, \num{441279}, \num{441087}, \num{440235}, \num{440229}, \num{439986}, \num{439727}, \num{438267}, \num{438263}, \num{437759}, \num{437247}, \num{434158}, \num{434143}, \num{433910}, \num{433903}, \num{433843}, \num{433786}, \num{433278}, \num{433151}, \num{432114}, \num{432111}, \num{432051}, \num{431799}, \num{431606}, \num{430079}, \num{424191}, \num{422397}, \num{420351}, \num{417247}, \num{417086}, \num{416255}, \num{415215}, \num{415102}, \num{413183}, \num{409323}, \num{409210}, \num{407530}, \num{407474}, \num{407022}, \num{406967}, \num{406527}, \num{401214}, \num{401022}, \num{393109}, \num{393095}, \num{392979}, \num{392727}, \num{392591}, \num{392302}, \num{391294}, \num{388214}, \num{380222}, \num{380207}, \num{376799}, \num{376634}, \num{376630}, \num{376622}, \num{376430}, \num{376379}, \num{376375}, \num{376367}, \num{376126}, \num{375615}, \num{375423}, \num{372598}, \num{372590}, \num{372535}, \num{372527}, \num{371583}, \num{368246}, \num{368239}, \num{364410}, \num{364407}, \num{364399}, \num{363902}, \num{360407}, \num{359887}, \num{359645}, \num{359643}, \num{359535}, \num{358879}, \num{358527}, \num{357237}, \num{356733}, \num{355695}, \num{355551}, \num{354687}, \num{351709}, \num{351707}, \num{350591}, \num{347615}, \num{347518}, \num{343670}, \num{343663}, \num{341870}, \num{341630}, \num{339838}, \num{339823}, \num{327447}, \num{325287}, \num{324533}, \num{323316}, \num{311214}, \num{311022}, \num{310966}, \num{310959}, \num{310846}, \num{310845}, \num{309167}, \num{307199}, \num{302775}, \num{302718}, \num{301046}, \num{300983}, \num{278334}, \num{278255}, \num{278142}, \num{276462}, \num{276407}, \num{255859}, \num{255607}, \num{245561}, \num{244597}, \num{243571}, \num{243323}, \num{243063}, \num{243007}, \num{242815}, \num{242551}, \num{236663}, \num{235391}, \num{227445}, \num{225405}, \num{223355}, \num{211837}, \num{211323}, \num{211319}, \num{210811}, \num{210303}, \num{200574}, \num{196464}, \num{196087}, \num{195839}, \num{195071}, \num{194417}, \num{194387}, \num{194163}, \num{194135}, \num{193522}, \num{193395}, \num{193143}, \num{192496}, \num{192244}, \num{180218}, \num{180211}, \num{180091}, \num{179963}, \num{179959}, \num{179711}, \num{179199}, \num{172031}, \num{147449}, \num{145403}, \num{131031}, \num{130271}, \num{129909}, \num{129407}, \num{128821}, \num{126773}, \num{126759}, \num{126582}, \num{126519}, \num{125815}, \num{124791}, \num{122677}, \num{118647}, \num{114491}, \num{114487}, \num{114479}, \num{113535}, \num{112511}, \num{106358}, \num{106106}, \num{106103}, \num{98149}, \num{98101}, \num{97647}, \num{81775}, \num{81530}, \num{81527}, \num{81022}, \num{65527}, \num{49151}]}

\medskip

$L_{\min,T,r} =$ \texttt{\footnotesize [\num{4640}, \num{9224}, \num{13616}, \num{16904}, \num{35360}, \num{46192}, \num{46256}, \num{49232}, \num{50708}, \num{57890}, \num{57953}, \num{57956}, \num{58148}, \num{58881}, \num{59056}, \num{65696}, \num{68671}, \num{68728}, \num{68923}, \num{68926}, \num{72758}, \num{72820}, \num{75044}, \num{77089}, \num{78902}, \num{78961}, \num{78964}, \num{82724}, \num{85080}, \num{87152}, \num{109603}, \num{109622}, \num{109665}, \num{109682}, \num{109874}, \num{111651}, \num{113714}, \num{143472}, \num{180881}, \num{267376}, \num{267697}, \num{269601}, \num{300132}, \num{300193}, \num{300198}, \num{308321}, \num{311361}, \num{311908}, \num{314881}, \num{367651}, \num{397412}, \num{397474}, \num{398505}, \num{398561}, \num{398753}, \num{399457}, \num{596065}, \num{1349729}]}

\medskip

$L_{\max,N,r} =$ \texttt{\footnotesize [\num{1486199}, \num{1424853}, \num{826465}, \num{825841}, \num{825717}, \num{506175}, \num{497627}, \num{493949}, \num{440426}, \num{436719}, \num{436607}, \num{436479}, \num{431583}, \num{430585}, \num{391276}, \num{383340}, \num{377964}, \num{376791}, \num{375775}, \num{374911}, \num{371071}, \num{367970}, \num{367713}, \num{367654}, \num{366975}, \num{366559}, \num{363895}, \num{358524}, \num{349325}, \num{349292}, \num{343143}, \num{339826}, \num{338815}, \num{332911}, \num{331639}, \num{325868}, \num{312556}, \num{310498}, \num{310322}, \num{310310}, \num{309695}, \num{309503}, \num{306679}, \num{305663}, \num{305143}, \num{304127}, \num{302562}, \num{302258}, \num{302179}, \num{301567}, \num{300522}, \num{300466}, \num{296959}, \num{293119}, \num{284138}, \num{283887}, \num{283807}, \num{273407}, \num{267755}, \num{236657}, \num{235903}, \num{199546}, \num{113023}, \num{106463}, \num{105587}, \num{105531}, \num{101690}, \num{101438}, \num{81010}, \num{79203}, \num{69487}, \num{69182}, \num{65170}, \num{64663}, \num{64567}, \num{64151}, \num{57287}, \num{56979}, \num{51175}, \num{47615}, \num{4095}]}

\subsection{Examples}

Here we only consider tilings that are \emph{aligned} to a  hexagonal grid fixed in advance. This precision matters when we count different tilings for a given rule.
When we mention fundamental domains, unless otherwise stated, this is for the group of translations.
When we mention isometries we include those whose linear part is a reflection.

The accompanying folder contains a picture of a periodic tiling for each minimal periodic rule.

\subsubsection{Without reflections}

\begin{figure}[htbp]
\begin{center}
\includegraphics[width=8cm]{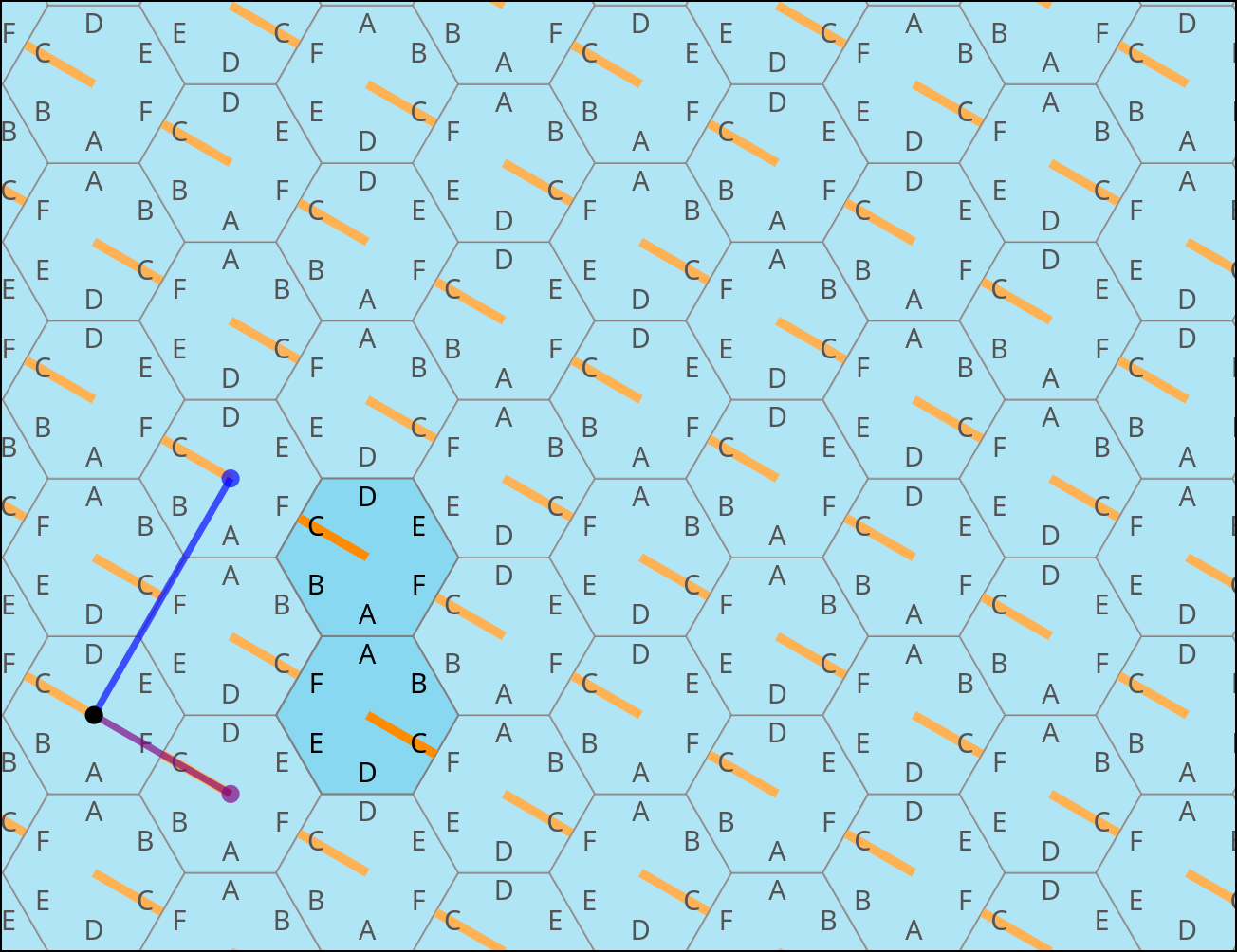}
\end{center}
\caption{Rule 311361 allows the pairs AA, BB, CF, DD and EE. It is a minimal periodic tiler. It is very rigid and only admits 6 tilings (only one up to rotation and translation), all determined by the orientation of the tile placed at a given hexagon. One is shown here, with a fundamental domain consisting of 2 hexagons. The tilings have a half-turn symmetry. We added a colour marking in each tile, from its centre to the middle of edge C.}
\label{fig-p2}
\end{figure}

\begin{figure}[htbp]
\begin{center}
\includegraphics[width=9.5cm]{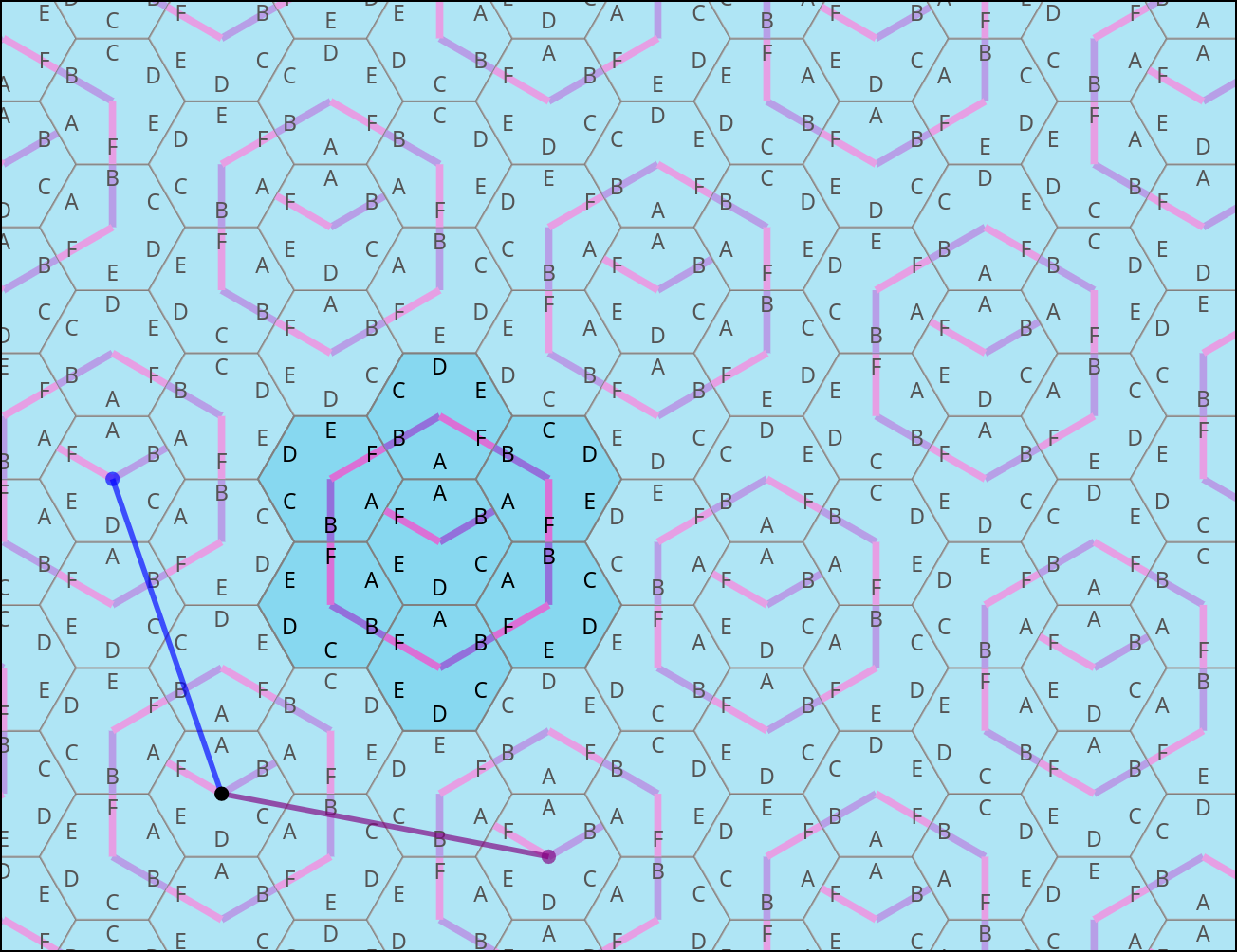}
\end{center}
\caption{Rule 68671 allows A to pair with any side, including itself, and the pairs BF, CC and DE. It is a minimal periodic tiler. One of its periodic tilings is shown here, with a fundamental domain having 7 hexagons. The central tile of each can be turned in any direction. As a consequence, the set of admitted tilings is infinite and has positive entropy. Some of the tilings are strongly translation periodic and moreover have an order 3 rotation symmetry.}
\label{fig-p21}
\end{figure}

\begin{figure}[htbp]
\begin{center}
\includegraphics[width=11cm]{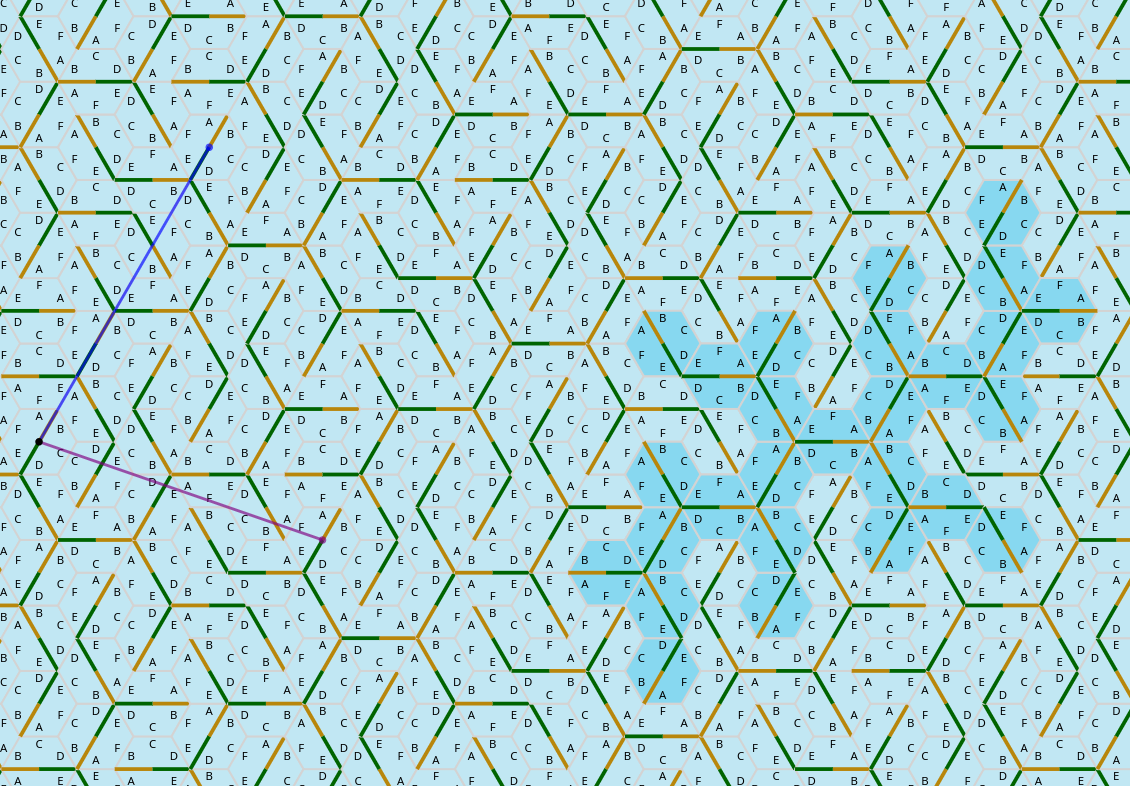}
\end{center}
\caption{Rule 126262 consists of the allowed pairs AB, AC, AE, AF, BD, BF, CC, CE, CF, DD and DE. It is a minimal periodic tiler. One of its periodic tilings is shown here, with a fundamental domain having 27 hexagons. By choosing the tile decoration to be two segments, one in brown from the centre to the AB corner and one opposite in green, we see connected components that are trees and the set of hexagons crossed by one component is a fundamental domain. It is symmetric under a half-turn, except for its central tile. Since it can be turned in two directions, the set of admitted tilings is infinite with positive entropy as on \Cref{fig-p21}.}
\label{fig-p53}
\end{figure}

\begin{figure}[htbp]
\begin{center}
\includegraphics[width=12cm]{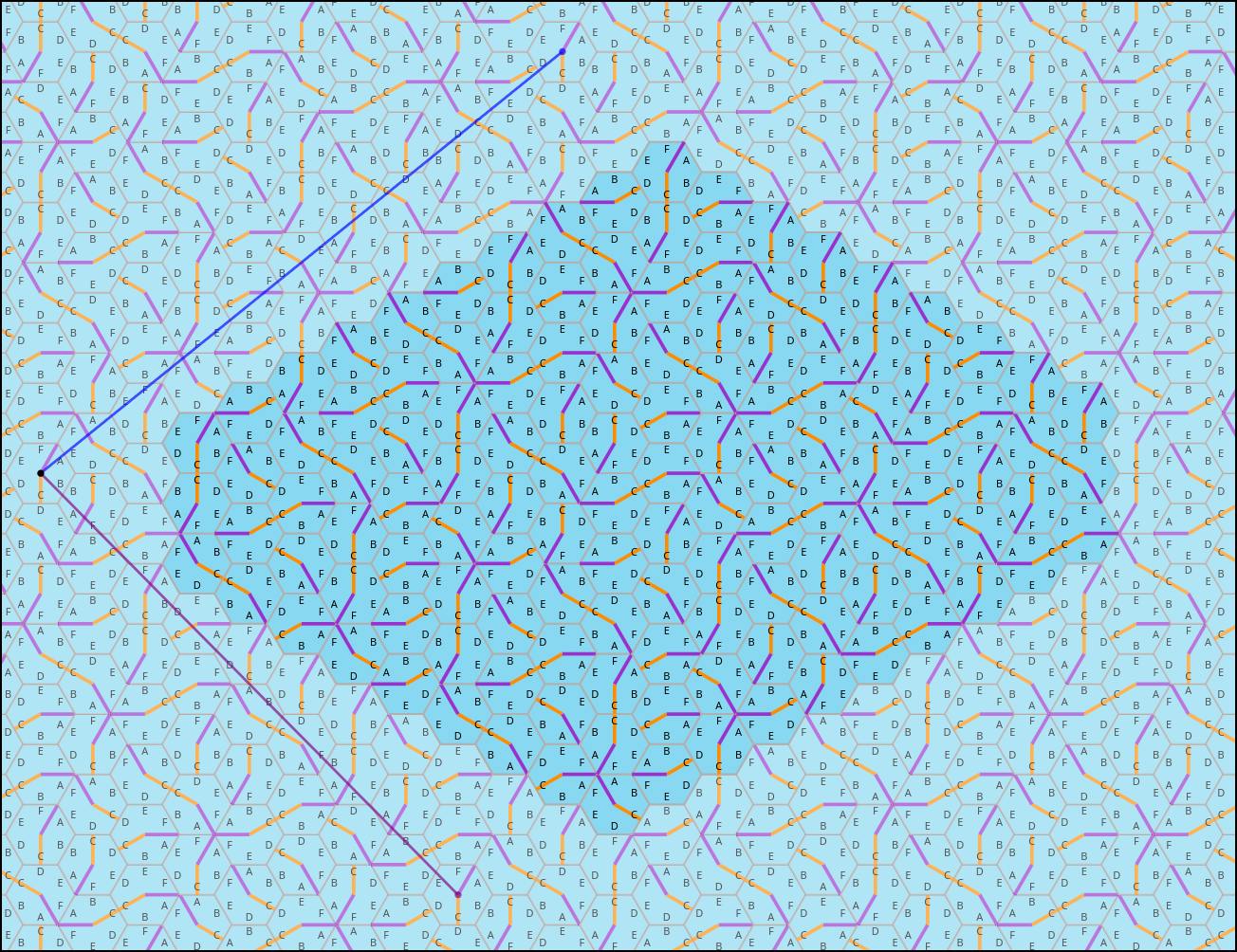}
\end{center}
\caption{Rule 204660 consists of the allowed pairs AC, AE, AF, BB, BD, BE, BF, CC, CD, DE, DF. It is a minimal periodic tiler. It is the one for which the periodic tiling, which was extracted from an automated corona filling, had the biggest fundamental domain, with 127 hexagons. We did not try to see if it admits tilings with smaller fundamental domains.}
\label{fig-p65}
\end{figure}

\begin{figure}[htbp]
\begin{center}
\includegraphics[width=10cm]{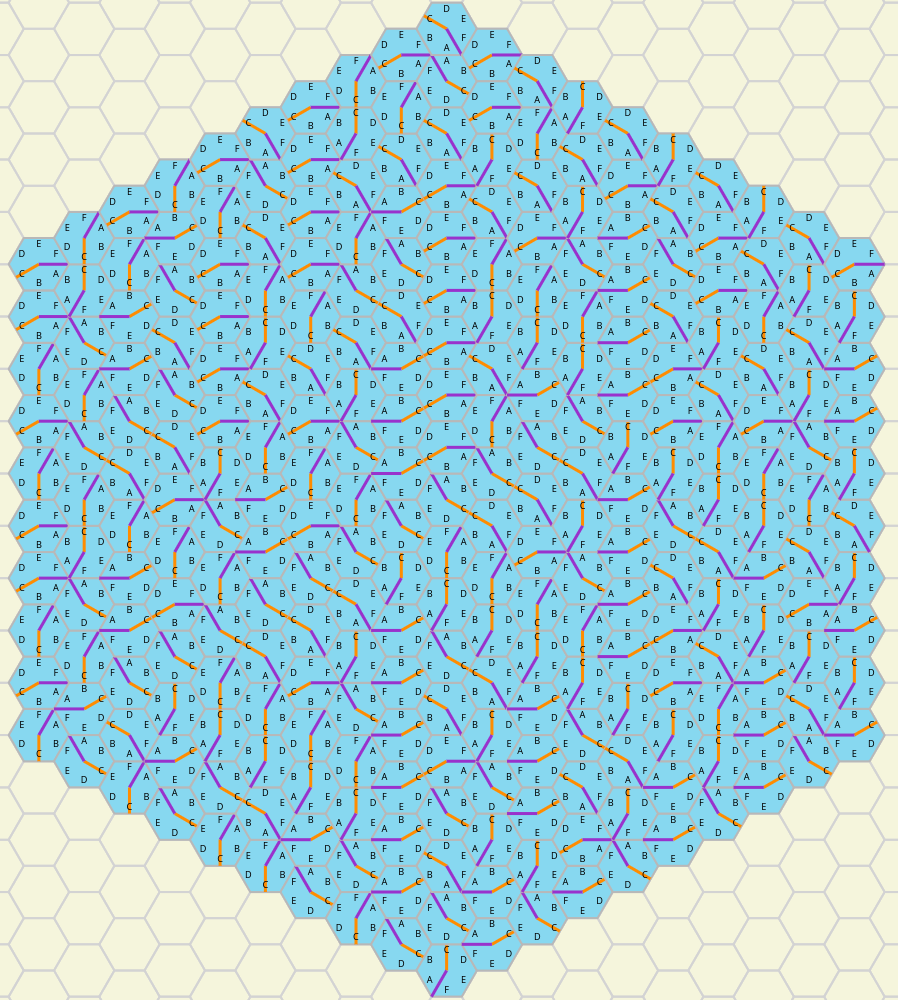}
\end{center}
\caption{Rule 179959 \emph{forbids} the following pairs: AD, BD, CF, DE, EE, EF and FF. Without reflections, it can tile up to 9 coronae around a given tile, but not 10. We show here an example of a 9-coronae neighbourhood of some central tile respecting the rule. To help see the orientation of each tile, we drew on each an orange segment from its centre to the middle of edge C and a purple one from the centre to the corner between edges A and F.}
\label{fig-179959}
\end{figure}

\FloatBarrier

\subsubsection{Reflections allowed}

If reflections are allowed, then every rule that can tile has a periodic tiling with a fundamental domain with at most 40 hexagons (though this drops to 10 hexagons if the fundamental domain is relative to the full isometry group).

\begin{figure}[htbp]
\begin{center}
\includegraphics[width=6cm]{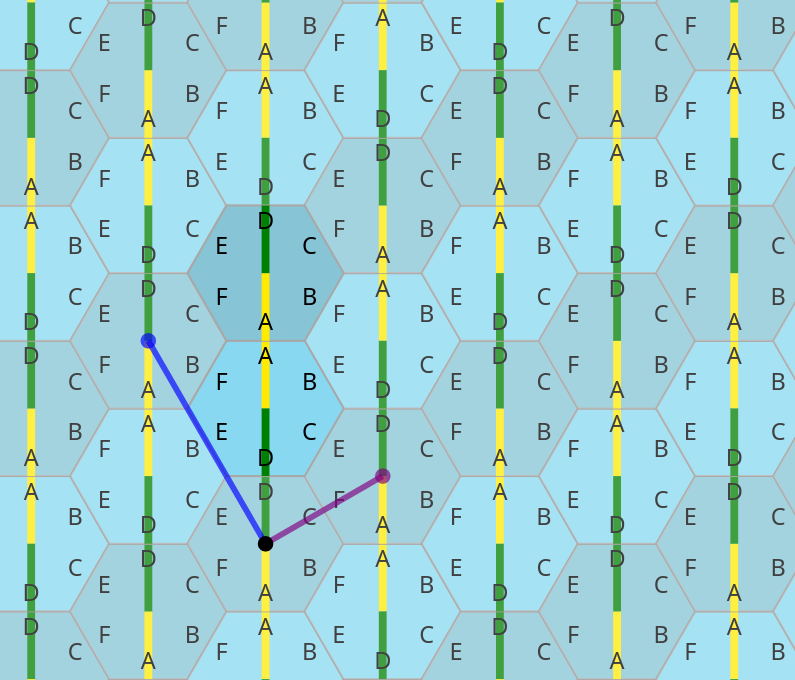}
\end{center}
\caption{Rule 58881 allows the pairs AA, BE, BF, CE, CF and DD. It forces the shown tiling up to reflection, rotation and translation.}
\label{fig-r-7}
\end{figure}

\begin{figure}[htbp]
\begin{center}
\includegraphics[width=12cm]{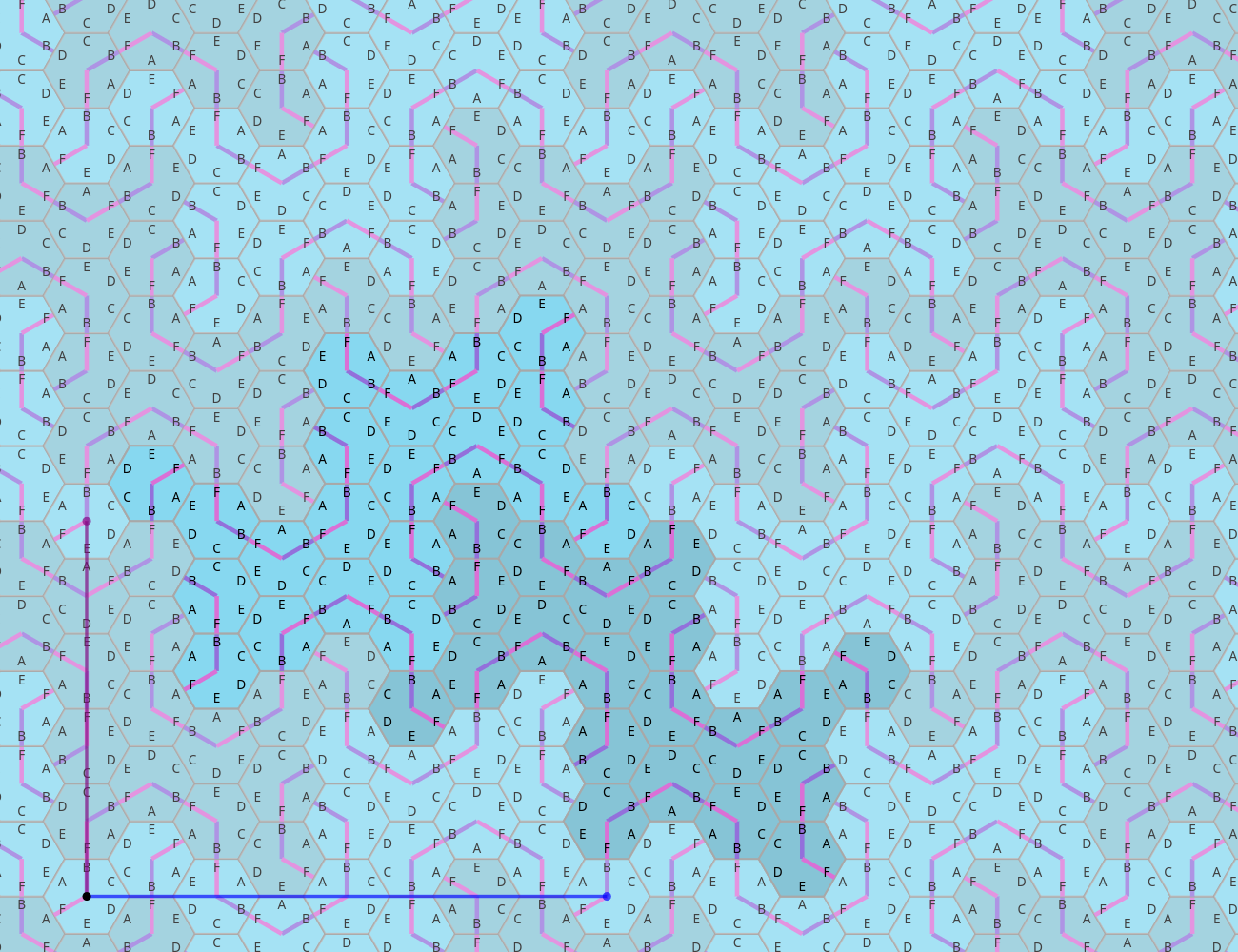}
\end{center}
\caption{Rule 68923 allows A to match with any edge but C, plus the pairs BD, BF, CC and DE. The shown periodic tiling has a translation fundamental domain with 40 hexagons. It has reflection and half-turn symmetries.}
\label{fig-r-48}
\end{figure}

\begin{figure}[htbp]
\begin{center}
\includegraphics[width=10.5cm]{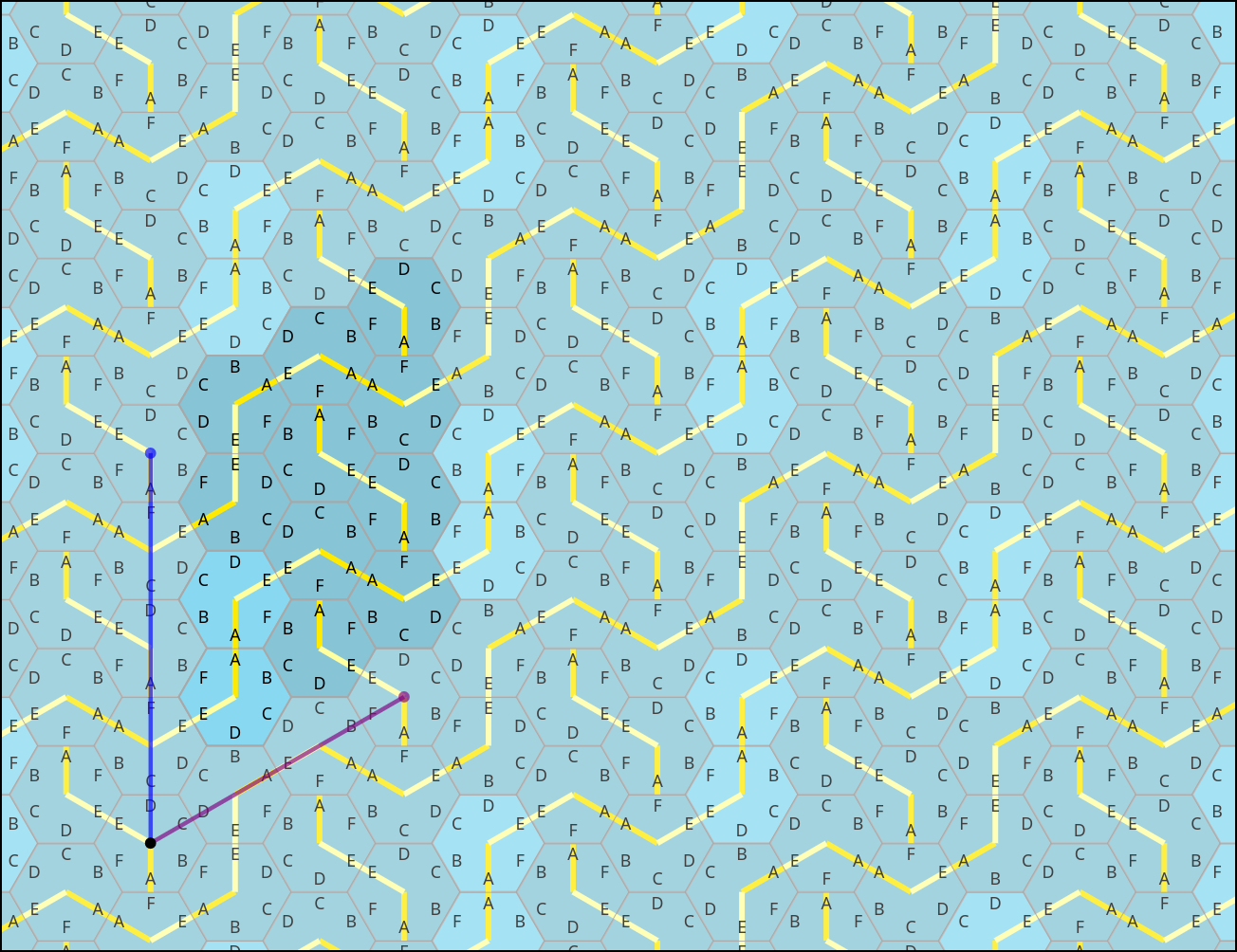}
\end{center}
\caption{Rule 267697 allows the pairs AA, AE, AF, BC, BD, BF, CD and EE. The shown periodic tiling has a fundamental domain with 12 hexagons.}
\label{fig-r-27}
\end{figure}

\FloatBarrier

\subsection{Acknowledgements for \Cref{sec:edge}}\label{ack:2}

On 1 April 2026, the second author, Ortwin Schenker, sent a message to a discussion group including: ``it is a pleasure to announce that a reflection symmetric simply marked hex aperiodic monotile was found!''.
Actually it was an April Fool's joke.
But this motivated the first author, Arnaud Chéritat, to see if such a thing could exist. Since, depending on whether the symmetry axis runs through corners or edge midpoints, there are either 40 or 544 rules up to symmetry, the first case could be completely handled by hand. The second could be handled using the computer to reduce the number of cases to be checked, using the order structure on the set of rules, as explained in \Cref{sub:def}.
Soon followed the order 3 and order 2 rotational symmetry cases.
In all cases, there was no aperiodic monotile.
The first author then undertook the classification without any symmetry assumption in November 2026.

\medskip

AI use: the first author used Google Search AI for programming tips of the following sort: ``What efficient SAT solver is recommended for tiling problems?'', ``What is the syntax in this programming language for this command in this library?'', ``How to convert «exactly one of these variables is true» efficiently to conjunctive normal form?'', etc. This AI is sometimes not able to cite its sources but the existing codebase for its training is certainly part of it and includes work of Craig Kaplan \cite{Kaplan}.

We used Mistral AI and Claude AI to correct typos, grammar, and language style in a few places. Claude could not refrain from signalling a few math typos too.

\subsection{About reflections}

The Walton--Whittaker aperiodic monotile \cite{WaWhi} is a hexagon with an edge rule, that can tile with its reflection, but only non-periodically. It does not contradict our result because, in their case, the reflection modifies the set of side labels (A, B, \ldots, F) allowed to match.

\begin{figure}[htbp]
\begin{center}
\includegraphics[scale=0.45]{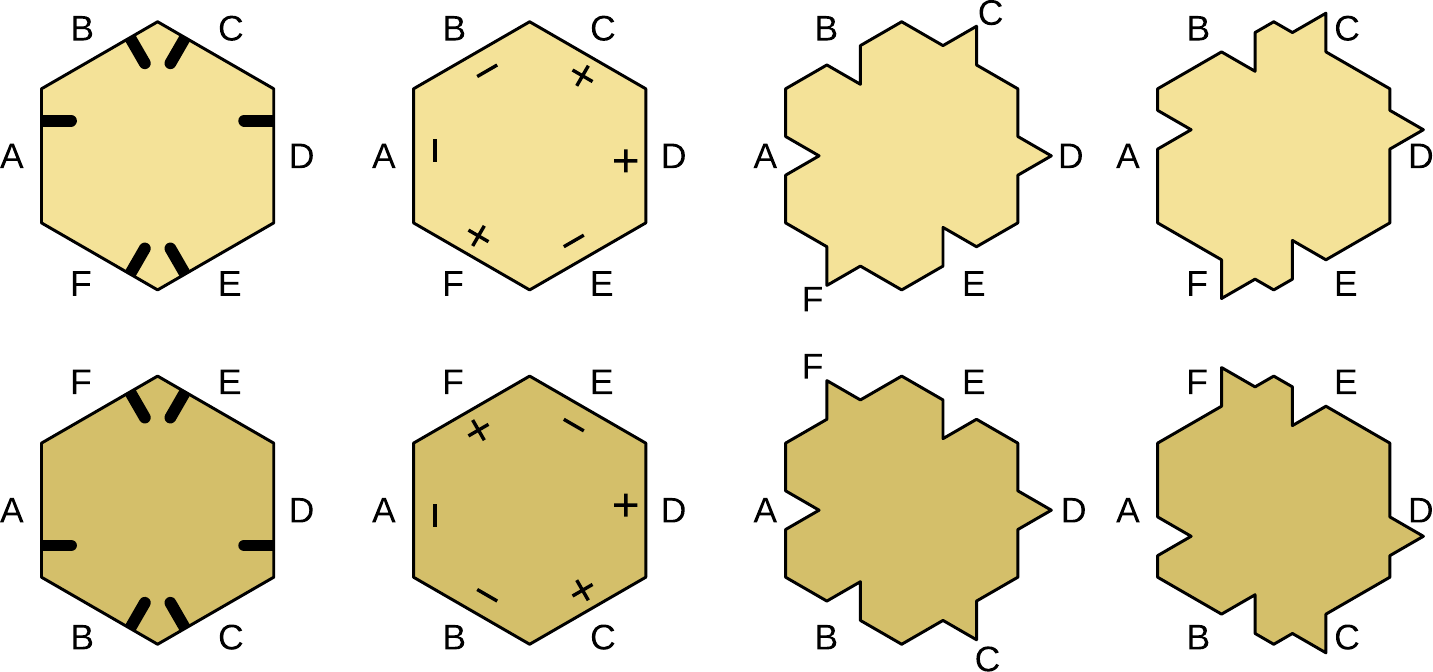}
\end{center}
\caption{Top row: four variations of the tile known as $\mathbf{R1}$ and called the \emph{undertile} in \cite{undertile}. Thick marks must match by continuation. Plus and minus signs can only match by being opposite. Bottom row: reflected tiles.}
\label{fig-hex-var}
\end{figure}

Actually, what it means to reflect a tile can be subtle.
Consider \Cref{fig-hex-var}. The top row shows four equivalent variations of the same edge rule.
The bottom row shows the reflection of the top row.
In the first column, the tile and its reflection are identical after a half-turn rotation.
In the second and third, they are different, though we can still assemble a tile and its reflection.
In the last, a tile never matches with its reflection.
Working with pure labels A, B, \ldots, F, we see that in the first column, A in the top tile can match with D in the same tile but not with D in the reflected tile.
In the second column, A can match with D both on the tile and its reflection.
The second column (and the equivalent third one) can be simulated by an edge rule in our sense.

Let us also mention that edge rules could be extended in other ways (even without reflection). For instance, we could add to one of our rules that for each tile, at most one of its edges among A, B and C can match with an F. Our search does not cover such extensions.



\printbibliography


\end{document}